\documentclass[final]{siamltex}

\usepackage{amsmath,amsbsy,amscd,amssymb,graphicx, epsfig,xcolor,subcaption,hyperref,pgfplots,tikz,pgf,float,tikz-3dplot,cite}
\usetikzlibrary{arrows}

\usepackage[misc]{ifsym}
\usepackage[linesnumbered,ruled,vlined]{algorithm2e}

\usepackage{float}
\usepackage{makecell} 
\usepackage{multirow,todonotes}
\DeclareMathAlphabet\mathbfcal{OMS}{cmsy}{b}{n}

\DeclareMathAlphabet{\mathpzc}{OT1}{pzc}{m}{it}

\newcommand{\Rey}{\mathrm{Re}}

\newcommand{\ff}{{\bf{f}}}
\newcommand{\uu}{{\bf{u}}}
\newcommand{\vv}{{\bf{v}}}
\newcommand{\ww}{{\bf{w}}}
\newcommand{\yy}{{\bf{y}}}
\newcommand{\nn}{{\bf{n}}}
\newcommand{\bg}{{\bf{g}}}
\newcommand{\HH}{{\bf{H}}}
\newcommand{\LL}{{\bf{L}}}
\newcommand{\VV}{{\bf{V}}}
\newcommand{\BB}{{\bf{B}}}
\newcommand{\XX}{{\bf{X}}}

\newcommand{\Yy}{{\mathrm{Y}}}

\newcommand{\qq}{{\mathrm{Q}}}
\newcommand{\hh}{{\mathrm{H}}}

\newcommand{\Pec}{\mathrm{Pe}}
\newcommand{\Dam}{\mathrm{Da}}

\usepackage{booktabs,array}                  

\def\bH{\mathbf{H}}

\DeclareMathOperator*{\esssup}{ess\,sup}

\title{Modeling, analysis, and simulation of indoor radon transport under different ventilation strategies
}
\author{Mar\'ia Gabriela Armentano\footnotemark[2] \thanks{Departamento de Matem\'atica, Facultad de Ciencias Exactas y Naturales, Universidad de Buenos Aires, CP 1428, Argentina, \texttt{mmendiluce@dm.uba.ar}, \texttt{garmenta@dm.uba.ar}}
\and
Andrea Ceretani\thanks{IMAS-UBA-CONICET, Buenos Aires, CP 1428, Argentina, \texttt{aceretani@dm.uba.ar}}
\and
Mauricio Mendiluce\footnotemark[2] \footnotemark[1]
\and
Sebasti\'an Oriolo
\thanks{IGEBA-UBA-CONICET, Buenos Aires, CP1428, Argentina, \texttt{seba.oriolo@gmail.com}
}
}

\begin{document}  

\maketitle

\begin{abstract} 
We develop and analyze a mathematical framework for modeling indoor radon transport under different ventilation strategies, including passive ventilation through do-nothing boundary conditions, and investigate its behavior numerically. Indoor airflow is described by the stationary incompressible Navier-Stokes equations, coupled with an advection-diffusion-reaction equation for radon transport. The resulting problem is analyzed in a unified framework that includes both full Dirichlet and mixed velocity boundary conditions. We establish existence and uniqueness of weak solutions under suitable assumptions, together with a maximum principle and continuous dependence estimates. 
A finite element approximation based on Taylor-Hood elements is introduced and analyzed. In particular, we establish a uniform discrete inf-sup condition in the presence of passive openings. The proposed
method is
then applied to compare different ventilation configurations involving forced and passive devices.
The numerical results, obtained from two-dimensional simulations, show substantial reductions in indoor radon concentration and highlight the influence of the location and interaction of the ventilation mechanisms. In particular, the use of the do-nothing boundary condition allows both the direction and magnitude of the airflow through passive openings to be determined as part of the solution, providing a flexible framework for the analysis of indoor ventilation strategies based on relatively low-cost resources.
\end{abstract}



\section{Introduction}
Radon ($^{222}\mathrm{Rn}$) is a naturally occurring radioactive gas generated by the decay of uranium-bearing materials in rocks and soils. Once released from the ground, radon may enter buildings through foundations, cracks, joints, and other openings, and accumulate in poorly ventilated indoor environments. Prolonged exposure to elevated indoor radon concentrations represents an important health concern, particularly because of its association with an increased risk of lung cancer, \cite{Darby2005,WHO2009,Turner2011,Rodriguez2018}. Consequently, the development and assessment of effective strategies for reducing indoor radon levels have received considerable attention, see e.g. \cite{EPA2011, EURATOM2013}.

Ventilation is one of the main mechanisms for reducing indoor radon concentrations, as it promotes the replacement of high-radon
indoor air with radon-free or low-radon air. Its effectiveness, however, depends not only on the ventilation rate, but also on the location and type of the ventilation devices and on the airflow patterns generated inside the building. Mathematical modeling provides a useful framework for studying these effects and for comparing different ventilation configurations under controlled conditions.

In this work, indoor airflow is modeled by the stationary incompressible Navier-Stokes equations, coupled with an advection-diffusion-reaction equation describing radon transport, diffusion, and radioactive decay. Different ventilation mechanisms are incorporated through appropriate boundary conditions for the velocity field. In particular, passive ventilation openings are described by the classical do-nothing boundary condition, \cite{Gr1991}. In contrast to formulations in which the velocity or the air-change rate is prescribed at an opening, this condition does not impose in advance either the direction or the magnitude of the flow. Instead, the airflow through a passive opening is determined as part of the solution of the problem. This allows forced and passive ventilation mechanisms to be considered within a common mathematical framework.

Besides the modeling aspects, we study the main analytical properties of the resulting coupled problem. A weak formulation is introduced in appropriate Sobolev spaces, and existence and uniqueness of weak solutions are established under suitable assumptions on the data and the dimensionless parameters. The presence of passive openings requires particular attention in the treatment of the velocity-pressure formulation. While the classical full Dirichlet case leads to the pressure space $\mathrm{L}_0^2(\Omega)$, the presence of an outflow boundary naturally leads to $\mathrm{L}^2(\Omega)$. The corresponding inf-sup condition was recently established in the preprint \cite{BrRi2025}; here, we provide an alternative proof based on the classical result for zero-mean functions and the construction of a velocity field with nonzero flux through the outflow boundary. We also establish a maximum principle for the radon concentration and continuous dependence estimates for the scalar variable.

The coupled problem is then approximated using the Finite Element Method. The well-known $\mathbf{P}_2\mathrm{P}_1$ Taylor-Hood elements are employed for the velocity-pressure pair, together with quad\-ratic finite elements for the radon concentration; see, for example, \cite{girault1986,Verfurth1985}. For the velocity-pressure approximation, we prove a uniform discrete inf-sup condition for the mixed boundary setting, extending the classical result for full Dirichlet case. The
resulting nonlinear algebraic system is solved by Newton's method. The numerical model is applied to a reference indoor configuration for which different ventilation strategies are considered. These include supply and exhaust fans, air exchangers, and passive air vents, arranged in different configurations and at different heights. The simulations, performed in a two-dimensional setting, allow us to analyze the resulting airflow and radon distributions and to compare the effectiveness of the different ventilation strategies.

The numerical experiments show substantial reductions in average radon concentration for all the configurations considered, while also revealing significant differences among them. In particular, the results highlight the relevance of the location of the ventilation devices and of the interaction between forced and passive openings. The simulations also illustrate a distinctive feature of the do-nothing boundary condition: depending on the ventilation configuration, a passive opening may act either as an inlet or as an outlet, with the direction and magnitude of the flow determined by the solution rather than prescribed beforehand.

The remainder of the paper is organized as follows. Section \ref{sec:prob} introduces the mathematical formulation of the coupled flow and transport problem and establishes its main analytical properties. Section \ref{sec:num} presents and analyzes the finite element approximation of the problem and describes the Newton iterative scheme used to solve the resulting discrete system. Section \ref{sec:appl} applies the general framework to indoor radon transport, describes the ventilation strategies under consideration, and presents the numerical experiments in a two-dimensional scenario. Finally, Section \ref{sec:concl} summarizes the main conclusions.

\section{Transport problem}\label{sec:prob} In this section, we introduce a general mathematical framework for the coupled flow and transport problem considered throughout this work. Let $\Omega\subset\mathbb{R}^d$, $d=2$ or $d=3$, be an open, connected, and bounded set with a Lipschitz boundary $\Gamma=\partial\Omega$. Also, let $\Gamma_o$ and $\Gamma_N$ be two relatively open subsets of $\Gamma$ with $|\Gamma_o|\geq 0$ and $|\Gamma_N|>0$. Notice that $\Gamma_o=\emptyset$ or $|\Gamma_o|>0$. We define $\Gamma_D^v=\Gamma\setminus\Gamma_o$ and $\Gamma_D^u=\Gamma\setminus\Gamma_N$, and assume that $|\Gamma_D^v|>0$ and $|\Gamma_D^u|>0$. We consider the following flow and transport problem,

\begin{align}
    \label{eq:mom}\vv\cdot\nabla\vv-\frac{1}{\Rey}\Delta\vv+\nabla p=\,&\bg&\text{in}\quad&\Omega,&\\
    \label{eq:div}\nabla\cdot\vv=\,&0&\text{in}\quad&\Omega,\\
    \label{eq:adr}\vv\cdot\nabla u -\frac{1}{\Pec}\Delta u+ \Dam\, u=\,&g&\text{in}\quad&\Omega,&\\
    \label{bc:dir-v}\vv=\,&\vv_d&\text{on}\quad&\Gamma_D^v,&\\
    \label{bc:don}\frac{1}{\Rey}\frac{\partial\vv}{\partial\nn}=\,&\nn p&\text{on}\quad&\Gamma_{o},\\
    \label{bc:dir-u}u=\,&u_d&\text{on}\quad&\Gamma_D^u,&\\
    \label{bc:neu}\frac{\partial u}{\partial\nn}=\,&0&\text{on}\quad&\Gamma_N.&
\end{align}

If $\Gamma_o=\emptyset$, the boundary condition \eqref{bc:dir-v} is imposed on the whole boundary $\Gamma$ and the boundary condition \eqref{bc:don} becomes superfluous. The parameters $\Rey>0$ and $\Pec>0$ represent the Reynolds and P\'eclet numbers. Regarding $\Dam$ we assume that it is nonnegative. When $\Dam>0$, it represents the Damk\"ohler number.

Let $\mathrm{L}^2(\Omega;\mathbb{R}^m)$ and $\hh^1(\Omega;\mathbb{R}^m)$ be the usual Lebesgue and Sobolev spaces for $\mathbb{R}^m$-valued functions, where $m\in\{1,2,3\}$. If $m=1$, we denote these spaces as $\mathrm{L}^2(\Omega)$ and $\hh^1(\Omega)$, respectively. If $m\in\{2,3\}$, we denote them as $\LL^2(\Omega)$ and $\HH^1(\Omega)$. Also, let $\HH_0^1(\Omega)\subset\HH^1(\Omega)$ and $\hh_0^1(\Omega)\subset \hh^1(\Omega)$ be the usual subspaces of functions with zero trace on the domain boundary. Finally, let $\mathrm{L}_0^2(\Omega)=\{q\in \mathrm{L}^2(\Omega)\,:\,\int_\Omega q=0\}$. The norm in $\mathrm{L}^2(\Omega;\mathbb{R}^m)$ for $m\in\{1,2,3\}$ is denoted by $|\cdot|$. More generally, the norm in any space $W$ is denoted by $\|\cdot\|_W$ unless explicitly stated otherwise.   

We define
\begin{align*}
\qq=\,&\left\{\begin{array}{lcl}
\mathrm{L}_0^2(\Omega)&\quad\text{if}\quad &\Gamma_o=\emptyset,\\[0.2cm]
\mathrm{L}^2(\Omega)&\quad\text{if}\quad &|\Gamma_o|>0,
\end{array}\right.\\[0.2cm]
\XX=\,&\left\{\begin{array}{lcl}
\HH_0^1(\Omega)&\quad\text{if}\quad &\Gamma_o=\emptyset,\\[0.2cm]
\HH^1_{\Gamma_D^v}(\Omega)&\quad\text{if}\quad &|\Gamma_o|>0,
\end{array}\right.\\[0.2cm]
\Yy=\,&\hh^1_{\Gamma_D^u}(\Omega).
\end{align*}
where 
\begin{equation*}
    \HH^1_{\Gamma_D^v}(\Omega)=\{\ww\in\HH^1(\Omega)\,:\,{\boldsymbol{\mathrm{Tr}}}\,_{\Gamma_D^v}\ww=0\}\quad\text{and}\quad
    \hh^1_{\Gamma_D^u}(\Omega)=\{w\in \hh^1(\Omega)\,:\,\mathrm{Tr}\,_{\Gamma_D^u} w=0\}.
\end{equation*}
Here, $\boldsymbol{\mathrm{Tr}}\,_{\Gamma_D^v}$ and $\mathrm{Tr}\,_{\Gamma_D^u}$ denote the trace operators on $\Gamma_D^v$ and $\Gamma_D^u$, respectively.

Since $\Omega$ has a Lipschitz boundary, Poincar\'e inequalities hold for functions in both $\XX$ and $\Yy$. Consequently, the norms $\|\cdot\|_{\XX}$ and $\|\cdot\|_{\Yy}$ inherited from $\HH^1(\Omega)$ and $\hh^1(\Omega)$, respectively, are equivalent to the corresponding $\mathrm{L}^2$ gradient norms. We consider the spaces $\XX$ and $\Yy$ endowed with these norms. In both cases, we denote them by  $\|\cdot\|$, i.e.
\begin{equation*}
\|\ww\|=|\nabla\ww|,\quad\forall\,\ww\in \XX,\quad\text{and}\quad \|w\|=|\nabla w|,\quad\forall\,w\in \Yy.  
\end{equation*}

From now on we assume that $\bg\in \XX'$ and $g\in \Yy'$, where $\XX'$ and $\Yy'$ denote the dual spaces of $\XX$ and $\Yy$, respectively. The same notation $\langle\cdot,\cdot\rangle$ is used for the dual pairing associated to the spaces $\XX$ and $\Yy$ , i.e.
\begin{equation*}
\langle\bg,\ww\rangle=\langle\bg,\ww\rangle_{\XX',\XX},\quad\forall\,\bg\in\XX',\ww\in \XX,
\end{equation*}
and
\begin{equation*}
\langle g,w\rangle=\langle g, w\rangle_{\Yy',\Yy},\quad\forall\,g\in \Yy',w\in \Yy.    
\end{equation*}
Additionally, we assume that $\vv_d\in \HH^{1/2}(\Gamma_D^v)$ and $u_d\in \hh^{1/2}(\Gamma_D^u)$, where $\HH^{1/2}(\Gamma_D^v)$ and $\hh^{1/2}(\Gamma_D^u)$ denote the usual trace spaces on $\Gamma_D^v$ and $\Gamma_D^u$ for functions in $\HH^1(\Omega)$ and $\hh^1(\Omega)$, respectively. If $\Gamma_o=\emptyset$, we further assume that
\begin{equation*}
\int_\Gamma\vv_d\cdot\mathbf{n}=0.
\end{equation*}
It follows that there exist extension functions $\tilde{\vv}_d\in \HH^1(\Omega)$ and $\tilde{u}_d\in \hh^1(\Omega)$ such that
\begin{equation*}
\nabla\cdot\tilde{\vv}_d=0\qquad\text{in}\quad\Omega,\quad
\tilde{\vv}_d|_{\Gamma_D^v}=\vv_d,\qquad
\tilde{u}_d|_{\Gamma_D^u}=u_d.
\end{equation*}
Also, there exist constants $C_E,C_e>0$, depending only on $\Omega$ and the corresponding boundary portion where the data is prescribed, such that
\begin{equation}\label{eq:ConstExt}
\|\tilde{\vv}_d\|_{\HH^1(\Omega)}\leq  C_E\|\vv_d\|_{\HH^{1/2}(\Gamma_{D}^v)},\quad\text{and}\quad
\|\tilde{u}_d\|_{\hh^1(\Omega)}\leq C_e\|u_d\|_{\hh^{1/2}(\Gamma_D^u)},
\end{equation}
see, e.g. \cite{Ga2011,girault1986}. 

We consider the following weak formulation for the flow and transport problem \eqref{eq:mom}-\eqref{bc:neu}: Find $(\vv,p,u)$, where $\vv=\tilde{\vv}+\tilde{\vv}_d$, $u=\tilde{u}+\tilde{u}_d $ with  $(\tilde{\vv},p,\tilde{u})\in \XX\times \qq \times \Yy$, such that
\begin{align}
\label{eq:weak-mom}\int_\Omega(\vv\cdot\nabla)\vv\cdot\ww+\frac{1}{\Rey}\int_\Omega \nabla\vv:\nabla\ww-\int_\Omega p\nabla\cdot\ww=\,&\langle\bg,\ww\rangle&\forall\,&\ww\in\XX,\\
\label{eq:weak-div}\int_\Omega q\nabla\cdot\vv =\,&0&\forall\,&q\in \qq,\\
\label{eq:weak-adr}\int_\Omega(\vv\cdot\nabla u)w+\frac{1}{\Pec}\int_\Omega\nabla u\cdot\nabla w+\Dam\int_\Omega uw=\,&\langle g,w\rangle&\forall\,&w\in \Yy.
\end{align}
If $(\vv,p,u)$ solves \eqref{eq:weak-mom}-\eqref{eq:weak-adr}, then we say that it is a weak solution to \eqref{eq:mom}-\eqref{bc:neu}.

A key ingredient in the analysis of mixed formulations is the stability of the coupling between the variables, which is typically expressed through an inf-sup condition. For $\Gamma_o=\emptyset$, the corresponding result with $\qq=\mathrm{L}_0^2(\Omega)$ is classical; see \cite{girault1986}. The case $|\Gamma_o|>0$, with $\qq=\mathrm{L}^2(\Omega)$, was recently proved in the preprint \cite{BrRi2025}. Here, we provide an alternative proof, based on the classical result for zero-mean functions and the construction of a velocity field with nonzero flux through $\Gamma_o$.

\bigskip

\begin{lemma}\label{Le:inf-sup}
Assume that $|\Gamma_o|>0$. There exists $\beta>0$ such that
\begin{equation}
    \inf_{\substack{q\in\qq\\ q\neq 0}} \,
    \sup_{\substack{\ww\in\XX\\ \ww\neq 0}}
    \frac{\int_\Omega q\nabla\cdot\ww}
    {|q|\|\ww\|}\geq\beta.
\end{equation}

\end{lemma}

\bigskip

\begin{proof}
Since $|\Gamma_o|>0$, $\qq=\mathrm{L}^2(\Omega)$ and $\XX=\HH_{\Gamma_D^ v}^1(\Omega)$. We first notice that it is enough to prove that for each $q\in\qq$, $q\neq 0$, there exists $\ww_q\in\XX$ such that 
\begin{equation*}
    \nabla\cdot\ww_q=q\qquad\text{and}\qquad
    \|\ww_q\|\leq C|q|,
\end{equation*}
for some constant $C>0$ independent of $q$. In fact, in that case we find that
\begin{equation*}
    \inf_{\substack{q\in\qq\\ q\neq 0}} \,
    \sup_{\substack{\ww\in\XX\\ \ww\neq 0}}
    \frac{\int_\Omega q\nabla\cdot\ww}
    {|q|\|\ww\|}\geq
    \inf_{\substack{q\in\qq\\ q\neq 0}} \,
    \frac{\int_\Omega q\nabla\cdot\ww_q}
    {|q|\|\ww_q\|}\geq\frac{1}{C}=:\beta>0.
\end{equation*}

A standard argument yields the existence of $\ww_0\in\XX$ with $\int_\Omega\nabla\cdot\ww_0\neq 0$. In fact, since $\Gamma_o$ is a relatively open subset of $\Gamma$ and $\Gamma$ is Lipschitz, there exist $\mathbf{x}_0\in\Gamma_o$, an open set $U\subset\mathbb{R}^d$ containing $\mathbf{x}_0$, and a Lipschitz function $\varphi$ such that $\Sigma:=U\cap\Gamma\subset\Gamma_o$ and, after a suitable rotation and translation of the coordinate system, $\mathrm{x}_d=\varphi(\mathbf{x}')$ for every $\mathbf{x}=(\mathbf{x}',\mathrm{x}_d)\in\Sigma$, where $\mathbf{x}'=(x_1,\ldots,x_{d-1})$, and $\Omega$ lies locally on one side of the graph of $\varphi$. Then, the outward unit normal vector to $\Omega$ along $\Sigma$ is given a.e. by
\begin{equation*}
    \mathbf{n}(\mathbf{x})=\sigma\frac{(\nabla\varphi(\mathbf{x}'),-1)}{\sqrt{1+|\nabla\varphi(\mathbf{x}')|^2}},\qquad \mathbf{x}=(\mathbf{x}',\mathrm{x}_d),
\end{equation*}
where $\sigma\in\{-1,1\}$ is chosen according to which side of the graph of $\varphi$ contains $\Omega$. From this, we observe that
\begin{equation*}
    |\mathbf{n}(\mathbf{x})\cdot\mathbf{e}_d|=\frac{1}{\sqrt{1+|\nabla\varphi(\mathbf{x}')|^2}}\geq \frac{1}{\sqrt{1+L^2}}=:\ell>0,\qquad \text{for a.e. }\mathbf{x}\in\Sigma,
\end{equation*}
where $L>0$ is a Lipschitz constant for $\varphi$ and $\mathbf{e}_d$ denotes the $d$-th vector of the canonical basis of $\mathbb{R}^d$. Therefore, we define $\mathbf{e}=\mathbf{e}_d$ or $\mathbf{e}=-\mathbf{e}_d$ choosing the sign so that
\begin{equation*}
\mathbf{n}\cdot\mathbf{e}\geq\ell>0,\qquad\text{a.e. on }\Sigma.    
\end{equation*}
Let $f\in C^\infty_c(U)$ be such that $f\geq 0$ and $f$ is nonzero on a subset of $\Sigma$ with positive measure (note that $\mathrm{supp}\,f\cap \Gamma\subset U\cap\Gamma=\Sigma$). Define $\ww_0=f\mathbf{e}$. Since $f\in C^\infty_c(U)$, we have
$\ww_0\in \mathbf{C}^\infty(\bar\Omega)$; in particular, $\ww_0\in\HH^1(\Omega)$. Moreover,
since $\mathrm{supp}\,\ww_0\subset U$, $U\cap\Gamma\subset\Gamma_o$, and
$\Gamma_o\cap\Gamma_D^v=\emptyset$, we have $U\cap\Gamma_D^v=\emptyset$ and so $\ww_0$ vanishes on
$\Gamma_D^v$. Thus, $\ww_0\in\XX$.

Finally, 
\begin{equation*}
\int_\Omega\nabla\cdot\ww_0=\int_\Gamma\ww_0\cdot\mathbf{n}=\int_\Sigma f(\mathbf{e}\cdot\mathbf{n})\geq\ell\int_\Sigma f>0.
\end{equation*}
Let $q\in\qq$. Define
\begin{equation*}
f_q=q-c_q\nabla\cdot\ww_0,
\end{equation*}
where
\begin{equation*}
    c_q=\frac{1}{m}\int_\Omega q\qquad\text{with}\qquad m=\int_\Omega\nabla\cdot\ww_0.
\end{equation*}
Since $f_q\in\mathrm{L}_0^2(\Omega)$, there exists $\vv_q\in\HH_0^1(\Omega)$ such that $\nabla\cdot\vv_q=f_q$ and $\|\vv_q\|\leq C_o|f_q|$, where the constant $C_o>0$ does not depend on $q$; \cite{girault1986}. Now define
\begin{equation*}
   \ww_q=\vv_q+c_q\ww_0. 
\end{equation*}
It is direct that $\ww_q\in\XX$ and $\nabla\cdot\ww_q=q$. Also,
\begin{equation*}
    \|\ww_q\|\leq \|\vv_q\|+|c_q|\|\ww_0\|\leq C_o|f_q|+|c_q|\|\ww_0\|.
\end{equation*}
Hölder's inequality gives that $|c_q|\leq m^{-1}|\Omega|^{1/2}|q|$. From this, we find that 
\begin{equation*}
|f_q|\leq (1+m^{-1}|\Omega|^{1/2}|\nabla\cdot\ww_0|)|q|.
\end{equation*}
Then, $\|\ww_q\|\leq C|q|$, where 
\begin{equation*}
C=C_o+m^{-1}|\Omega|^{1/2}(C_o|\nabla\cdot\ww_0|+\|\ww_0\|).
\end{equation*}
Notice that $C$ does not depend on $q$.
\end{proof}

\bigskip

We now turn to the well-posedness of the coupled flow and transport problem. Theorem \ref{thm:EU} below establishes the existence and uniqueness of a (small) weak solution under suitable smallness assumptions on data. The latter involve several constant values related to the extensions of the boundary data $\vv_d$ and $u_d$ to $\Omega$, the continuity of the operators defined by the nonlinear terms in Eqs. \eqref{eq:weak-mom} and \eqref{eq:weak-adr}, and the Poincar\'e inequality in $\XX$ and $\Yy$. To facilitate the presentation, we first define these constants. Those related to the boundary data lifting are the constants $C_E$ and $C_e$ introduced in \eqref{eq:ConstExt}. We define $C_{N}$ as a positive constant satisfying the following inequalities:
\begin{align*}
\left|\int_\Omega(\uu\cdot\nabla)\vv\cdot\ww\right|\leq\,& C_{N}\|\uu\|_{\HH^1(\Omega)}\|\vv\|_{\HH^1(\Omega)}\|\ww\|_{\HH^1(\Omega)},&\quad&\forall\,\uu,\vv,\ww\in\HH^1(\Omega),&\\[0.15cm]
\left|\int_\Omega(\ww\cdot\nabla u)v\right|\leq\,& C_{N}\|\ww\|_{\HH^1(\Omega)}\|u\|_{\hh^1(\Omega)}\|v\|_{\hh^1(\Omega)},&\quad&\forall\,\ww\in\HH^1(\Omega),\, u,v\in\hh^1(\Omega).&
\end{align*}

The constant $C_{N}$ arises from the continuous embedding $\hh^1(\Omega)\hookrightarrow \mathrm{L}^4(\Omega)$, so it depends only on $\Omega$ and the dimension $d$; see, e.g.  \cite{Ga2011,girault1986,temam1977}. Also, let $C_P$ and $C_p$ be positive constants that satisfy:
\begin{equation*}
    \|\ww\|_{\HH^1(\Omega)}\leq C_P\|\ww\|,\quad\forall\,\ww\in\XX,\qquad\text{and}\qquad
    \|u\|_{\hh^1(\Omega)}\leq C_p\|u\|,\quad\forall\,u\in\Yy.
\end{equation*}
These constants arise naturally from the Poincar\'e inequality in $\XX$ and $\Yy$, so they depend on $\Omega$ and the corresponding boundary part on which functions vanish, $\Gamma_D^v$ or $\Gamma_D^u$; see e.g. \cite{Gr1985}. Finally, we define 
\begin{align}
    C_1=\,&2C_N(\max\{C_P, C_p\})^2\max\{C_P,C_E\},\\[0.15cm]
    C_2=\,&C_N C_P(\max\{C_P,C_E\})^2.
\end{align}

We are now in a position to present the well-posedness result. Its proof relies on standard techniques, combining a fixed-point argument for the Navier–Stokes equations, the inf-sup condition in Lemma \ref{Le:inf-sup} for the recovery of the pressure, and the Lax–Milgram theorem for the transport equation. We provide the details for completeness.

\bigskip

\begin{theorem}\label{thm:EU} There exist $\varepsilon>0$ and $\tau>0$ such that if $\Rey\in(0,\varepsilon)$, $\Pec\in(0,\Rey)$, and $\bg$, $\vv_d$ satisfy
\begin{align}
\label{eq:lips}&C_1\Rey(\tau+\|\vv_d\|_{\HH^{1/2}(\Gamma_D^v)})<1, \\[0.15cm]
\label{eq:range}&\Rey\|\bg\|_{\XX'}+C_2\Rey(\tau+\|\vv_d\|_{\HH^{1/2}(\Gamma_D^v)})^2+C_E\|\vv_d\|_{\HH^{1/2}(\Gamma_D^v)}\leq\tau, 
\end{align}
then there exists a unique triplet $(\tilde{\vv},p,\tilde{u})\in \bar{\BB}_\tau\times \qq\times \Yy$ that satisfies Eqs. \eqref{eq:weak-mom} to \eqref{eq:weak-adr}, where $\bar{\BB}_\tau=\{\ww\in \XX\,:\,\|\ww\|\leq\tau\}$. 
\end{theorem}

\bigskip

\begin{proof}
Consider the restriction of Eq. \eqref{eq:weak-mom} to the subspace 
\begin{equation*}
\VV=\{\ww\in\XX\,:\,\nabla\cdot\ww=0 \text{ a.e. in }\Omega\},
\end{equation*}
i.e.,
\begin{equation}\label{eq:weak-mom-V}
    \frac{1}{\Rey}\int_\Omega\nabla \vv:\nabla\ww=\langle\bg,\ww\rangle-\int_\Omega(\vv\cdot\nabla)\vv\cdot\ww,\qquad\forall\,\ww\in\VV.
\end{equation}
Since $\vv=\tilde{\vv}+\tilde{\vv}_d$, Eq. \eqref{eq:weak-mom-V} can be written as
\begin{equation}\label{eq:weak-mom-V-2}
\frac{1}{\Rey}\int_{\Omega}\nabla\tilde{\vv}:\nabla\ww
=\langle\bg,\ww\rangle
-\int_\Omega
\big((\tilde{\vv}+\tilde{\vv}_d)\cdot\nabla\big)
(\tilde{\vv}+\tilde{\vv}_d)\cdot\ww\
-\frac{1}{\Rey}\int_{\Omega}\nabla\tilde{\vv}_d:\nabla\ww,
\quad \forall\,\ww\in\VV.
\end{equation}
Define $P:\VV\to\VV'$ and $S:\VV\to\VV'$ by
\begin{align*}
\langle P(\tilde{\vv}),\ww\rangle
=&\langle\bg,\ww\rangle
-\int_\Omega
\big((\tilde{\vv}+\tilde{\vv}_d)\cdot\nabla\big)
(\tilde{\vv}+\tilde{\vv}_d)\cdot\ww
-\frac{1}{\Rey}\int_{\Omega}\nabla\tilde{\vv}_d:\nabla\ww,&\quad \tilde{\vv},\ww\in\VV,&\
\\
\langle S(\tilde{\vv}),\ww\rangle
=&\frac{1}{\Rey}\int_{\Omega}\nabla\tilde{\vv}:\nabla\ww,&
\quad \tilde{\vv},\ww\in\VV.&
\end{align*}
Given that $\frac{1}{\Rey}\int_{\Omega}\nabla\tilde{\vv}:\nabla\ww
$ defines an inner product on $\VV$, it follows from the Riesz representation theorem that $S:\VV\to\VV'$ is an isomorphism. In particular, $S^{-1}(\ff)$ is the unique $\uu\in\VV$ such that
$$
\frac{1}{\Rey}\int_{\Omega}\nabla\uu:\nabla\ww
=\langle\ff,\ww\rangle,
\qquad\forall\,\ww\in\VV.
$$
Therefore, $F=S^{-1}\circ P:\VV\to\VV$ is well-defined, and $\tilde{\vv}\in\VV$ satisfies \eqref{eq:weak-mom-V-2} if and only if
$$
F(\tilde{\vv})=\tilde{\vv}.
$$

Let $\mathbf{x},\mathbf{y},\ww\in\VV$. Taking into consideration the identity
\begin{equation*}
    \langle P(\mathbf{x})-P(\mathbf{y}),\ww\rangle=-\int_\Omega ((\mathbf{y}+\tilde{\vv}_d)\cdot\nabla)(\mathbf{x}-\mathbf{y})\cdot\ww-
    \int_\Omega ((\mathbf{x}-\mathbf{y})\cdot\nabla)(\mathbf{x}+\tilde{\vv}_d)\cdot\ww,
\end{equation*}
standard computations yield that
\begin{align*}
|\langle P(\mathbf{x})-P(\mathbf{y}),\ww\rangle|\leq\,& 
C_NC_P^2\left(C_P\|\mathbf{x}\|+ C_P\|\yy\|+2C_E\|\vv_d\|_{\HH^{1/2}(\Gamma_D^v)}\right)\|\mathbf{x}-\yy\|\|\ww\|.
\end{align*}

Let $\tau>0$. From the above estimation, we deduce that if $\mathbf{x},\mathbf{y}\in\bar{\BB}_\tau\cap \VV$, then
\begin{align*}
\|P(\mathbf{x})-P(\mathbf{y})\|_{\VV'}\leq\,& 
2C_NC_P^2\left(C_P\tau+ C_E\|\vv_d\|_{\HH^{1/2}(\Gamma_D^v)}\right)\|\mathbf{x}-\yy\|\\
\leq\,&C_1\left(\tau+\|\vv_d\|_{\HH^{1/2}(\Gamma_D^v)}\right)\|\mathbf{x}-\yy\|.
\end{align*}
Then,
\begin{align}\label{eq:F-Lips}
    \|F(\mathbf{x})-F(\mathbf{y})\|=\,&\|S^{-1}(P(\mathbf{x})-P(\mathbf{y}))\|=\Rey\|P(\mathbf{x})-P(\mathbf{y})\|_{\VV'}\notag\\
    \leq\,& C_1\Rey(\tau+\|\vv_d\|_{\HH^{1/2}(\Gamma_D^v)})\|\mathbf{x}-\mathbf{y}\|.
\end{align}
Following similar arguments, we deduce that
\begin{align*}
    |\langle P(\mathbf{x}),\ww\rangle|\leq\,& \left(\|\bg\|_{\XX'}+ C_NC_P(C_P\|\mathbf{x}\|+C_E\|\vv_d\|_{\HH^{1/2}(\Gamma_D^v)})^2+\frac{C_E}{\Rey}\|\vv_d\|_{\HH^{1/2}(\Gamma_D^v)}\right)\|\ww\|.
\end{align*}
Then, for $\mathbf{x}\in\bar{\BB}_\tau\cap\VV$, we get that
\begin{equation*}
    \|P(\mathbf{x})\|_{\VV'}\leq     \|\bg\|_{\XX'}+C_2(\tau+\|\vv_d\|_{\HH^{1/2}(\Gamma_D^v)})^2+\frac{C_E}{\Rey}\|\vv_d\|_{\HH^{1/2}(\Gamma_D^v)}.
\end{equation*}
Therefore,
\begin{align}\label{eq:F-range}
    \|F(\mathbf{x})\|=\,&\|S^{-1}P(\mathbf{x})\|=\Rey\|P(\mathbf{x})\|_{\VV'}\notag\\
    \leq\,& \Rey\|\bg\|_{\XX'}+C_2\Rey(\tau+\|\vv_d\|_{\HH^{1/2}(\Gamma_D^v)})^2+C_E\|\vv_d\|_{\HH^{1/2}(\Gamma_D^v)}.
\end{align}

Using \eqref{eq:F-Lips} and \eqref{eq:F-range}, we deduce that there exist $\tau>0$ and $\varepsilon>0$ such that if $\Rey\in(0,\varepsilon)$ and  $\bg$, $\vv_d$ satisfy \eqref{eq:lips} and \eqref{eq:range}, then $F$ is a contraction from $\bar{\BB}_\tau\cap\VV$ into itself. Under these assumptions, the Banach Fixed Point Theorem ensures the existence of a unique $\tilde{\vv}\in\bar{\BB}_\tau\cap\VV$ that satisfies Eq. \eqref{eq:weak-mom-V-2}. From now on, we will work within this setting. 

We will now prove that there exists a unique $p\in\qq$ such that $(\vv,p)$ satisfies Eqs. \eqref{eq:weak-mom}-\eqref{eq:weak-div}. If $\Gamma_o=\emptyset$, then the result is known; see \cite{girault1986}. Thus, from now on we assume that $|\Gamma_o|>0$. 

Let $L:\XX\to\mathbb{R}$ be defined by
\begin{equation*}
    \langle L,\ww\rangle=
    \langle\bf g,\ww\rangle-\int_\Omega(\vv\cdot\nabla)\vv\cdot\ww-\frac{1}{\Rey}\int_\Omega\nabla\vv:\nabla\ww,\qquad\forall\,\ww\in\XX,
\end{equation*}
where $\vv=\tilde{\vv}+\tilde{\vv}_d$.
Notice that $L\in\XX'$ and $\langle L,\ww\rangle = 0$ for every $\ww \in \VV$, since  $\vv$ satisfies \eqref{eq:weak-mom-V}. Hence,
 $L\in\VV^\mathrm{o}$ where $\VV^\mathrm{o}$ denotes the annihilator of $\VV$, i.e.
\begin{equation*}
    \VV^\mathrm{o}=\{F\in\XX'\,:\,\langle F,\ww\rangle=0,\,\,\forall\,\ww\in\VV\}.
\end{equation*}
Also, let $B:\XX\to\qq'$ be defined by
\begin{equation*}
    \langle B(\ww),q\rangle=\int_\Omega q\nabla\cdot\ww,\qquad\forall\,\ww\in\XX, q\in\qq.
\end{equation*}
We observe that $\mathrm{ker}\,B=\VV$, where $\mathrm{ker}\,B$ denotes the kernel of $B$, i.e.
\begin{equation*}
    \mathrm{ker}\,B=\{\ww\in\XX\,:\,B(\ww)=0\}.
\end{equation*}
Indeed, the inclusion $\VV\subseteq\mathrm{ker}\,B$ is direct. In order to prove the reverse inclusion, consider $\ww\in\mathrm{ker}\,B$. Then
\begin{equation*}
    \int_\Omega q\nabla\cdot\ww=0,\qquad\forall\,q\in \qq=\mathrm{L}^2(\Omega).
\end{equation*}
Taking $q=\nabla\cdot\ww$, we deduce that $\nabla\cdot\ww=0$ a.e. in $\Omega$. Hence $\ww\in\VV$. Thus, $\mathrm{ker}\,B\subseteq\VV$, so that $\mathrm{ker}\,B=\VV$. 

Let $B^*:\qq\to\XX'$ be the adjoint of $B$, which is defined by
\begin{equation*}
    \langle B^*(q),\ww\rangle=\langle B(\ww),q\rangle=\int_\Omega q\nabla\cdot\ww,\qquad\forall\,q\in\qq,\ww\in\XX.
\end{equation*}
As in the classical case where $\Gamma_o=\emptyset$, the inf-sup condition in Lemma \ref{Le:inf-sup} implies that $\mathrm{ran}\,B^*$ is closed, where $\mathrm{ran}\,B^*$ denotes the range of $B^*$. Then, $\mathrm{ran}\,B^*=(\mathrm{ker}\,B)^\mathrm{o}$ and we find that
\begin{equation*}
    \mathrm{ran}\,B^*=\VV^\mathrm{o}.
\end{equation*}
Hence, there exists $p\in\qq$ such that $B^*p=-L$, i.e. such that $(\vv,p)$ satisfies Eqs. \eqref{eq:weak-mom}-\eqref{eq:weak-div}. Moreover, $p$ is unique. This is a direct consequence of the injectivity of $B^*$, which follows from the inf-sup condition in Lemma \ref{Le:inf-sup} as in the classical case. 

We finally observe that $(\tilde{\vv},p)$ is the unique pair in $\bar{\BB}_\tau\times\qq$ that satisfies Eqs. \eqref{eq:weak-mom}-\eqref{eq:weak-div}. In fact, assume that $(\tilde{\vv}_1,p_1),(\tilde{\vv_2},p_2)\in\bar{\BB}_\tau\times\qq$ satisfy Eqs. \eqref{eq:weak-mom}-\eqref{eq:weak-div}. Let $\mathbf{z}=\tilde{\vv}_1-\tilde{\vv}_2$. Taking $q=\nabla\cdot\mathbf{z}$ in Eq. \eqref{eq:weak-div}, we deduce that $\nabla\cdot\mathbf{z}=0$ a.e. in $\Omega$. Hence, $\mathbf{z}\in\VV$. Also, subtracting Eqs. \eqref{eq:weak-mom} corresponding to $(\tilde{\vv}_1,p_1)$ and $(\tilde{\vv_2},p_2)$, we get that 
\begin{equation*}
    \int_\Omega(\vv_1\cdot\nabla)\vv_1\cdot\ww-
    \int_\Omega(\vv_2\cdot\nabla)\vv_2\cdot\ww+
    \frac{1}{\Rey}\int_\Omega\nabla\mathbf{z}:\nabla\ww-
    \int_\Omega(p_1-p_2)\nabla\cdot\ww=0,\qquad\forall\,\ww\in\XX,
\end{equation*}
where $\vv_i=\tilde{\vv}_i+\tilde{\vv}_d$ for $i=1,2$. Taking $\ww=\mathbf{z}$, we find that
\begin{equation*}
    \int_\Omega(\vv_1\cdot\nabla)\vv_1\cdot\mathbf{z}-
    \int_\Omega(\vv_2\cdot\nabla)\vv_2\cdot\mathbf{z}+
    \frac{1}{\Rey}\|\mathbf{z}\|^2=0.
\end{equation*}
Equivalently,
\begin{equation*}
    \int_\Omega(\mathbf{z}\cdot\nabla)\vv_1\cdot\mathbf{z}+
    \int_\Omega(\vv_2\cdot\nabla)\mathbf{z}\cdot\mathbf{z}+
    \frac{1}{\Rey}\|\mathbf{z}\|^2=0.
\end{equation*}
From this, we deduce that

\begin{equation*}
    \frac{1}{\Rey}\|\mathbf{z}\|^2\leq  C_1(\tau+\|\vv_d\|_{\HH^{1/2}(\Gamma_D^v)})\|\mathbf{z}\|^2.
\end{equation*}
Combining this inequality with \eqref{eq:lips}, we find that  $\mathbf{z}=0$.  Therefore, $\tilde{\vv}_1=\tilde{\vv}_2=:\tilde{\vv}$. Subtracting Eqs. \eqref{eq:weak-mom} corresponding to $(\tilde{\vv},p_1)$ and $(\tilde{\vv},p_2)$, we get that 
\begin{equation*}
    \int_\Omega(p_1-p_2)\nabla\cdot\ww=0,\qquad\forall\,\ww\in\XX. 
\end{equation*}
Also, from the inf-sup condition in Lemma \ref{Le:inf-sup} we observe that
\begin{equation*}
    \beta|p_1-p_2|\leq \sup_{\scriptsize\begin{array}{l}\ww\in \XX\\\ww\neq 0\end{array}}\frac{\int_\Omega (p_1-p_2)\nabla\cdot\ww}{\|\ww\|}.
\end{equation*}
Therefore, $p_1=p_2=:p$.

It only remains to prove that there exists a unique $\tilde{u}\in\Yy$ such that $u = \tilde{u} + \tilde{u}_d$ satisfies Eq. \eqref{eq:weak-adr} where $\vv=\tilde{\vv}+\tilde{\vv}_d$ with $(\tilde{\vv},p)$  the unique pair in $\bar{\BB}_\tau\times\qq$ such that $(\vv,p)$ 
satisfies Eqs. \eqref{eq:weak-mom}-\eqref{eq:weak-div}. To this end, let $a_{\vv}:\Yy\times\Yy\to\mathbb{R}$ and $G:\Yy\to\mathbb{R}$ be defined by
\begin{align}
\label{eq:a}
\hspace*{-0.2cm}a_{\vv}(\tilde{u},w)=\,&\int_\Omega(\vv\cdot\nabla\tilde{u})w+\frac{1}{\Pec}\int_\Omega\nabla\tilde{u}\cdot\nabla w+\Dam\int_\Omega\tilde{u}w,\hspace{1.75cm}\forall\,\tilde{u},w\in\Yy,\\[0.2cm]
    \label{eq:G}\hspace*{-0.2cm}\langle G,w\rangle=\,&\langle g,w\rangle-\int_\Omega(\vv\cdot\nabla\tilde{u}_d)w-\frac{1}{\Pec}\int_\Omega\nabla\tilde{u}_d\cdot\nabla w-\Dam\int_\Omega\tilde{u}_dw,\quad\forall\,w\in\Yy.
\end{align}
Therefore, Eq. \eqref{eq:weak-adr} can be written as
$$ a_{\vv}(\tilde{u},w) = \langle G,w\rangle, \quad \forall\, w\in \Yy.$$
It is direct that $a_{\vv}$ is a bilinear form. Also, standard estimation techniques as above yield that 
$a_{\vv}$ is continuous since
\begin{align*}
    |a_{\vv}(\tilde{u},w)|\leq\,& \left(C_NC_p^2\|\vv\|_{\HH^1(\Omega)}+\frac{1}{\Pec}+C_p^2\Dam\right)\|\tilde{u}\|\|w\|,\qquad\forall\,\tilde{u},w\in\Yy.
\end{align*}
Finally, we observe that
\begin{align*}
    a_{\vv}(\tilde{u},\tilde{u})=\,&\int_\Omega(\vv\cdot\nabla\tilde{u})\tilde{u}+\frac{1}{\Pec}\|\tilde{u}\|^2+\Dam|\tilde{u}|^2\\
    \geq\,& -\left|\int_\Omega(\vv\cdot\nabla\tilde{u})\tilde{u}\right|+\frac{1}{\Pec}\|\tilde{u}\|^2\\
    \geq\,&\left(\frac{1}{\Pec}-C_NC_p^2\max\{C_P,C_E\}(\tau+\|\vv_d\|_{\HH^{1/2}(\Gamma_D^v)})\right)\|\tilde{u}\|^2\\
    \geq\,&\left(\frac{1}{\Pec}-C_1(\tau+\|\vv_d\|_{\HH^{1/2}(\Gamma_D^v)})\right)\|\tilde{u}\|^2.
\end{align*}
Then, using \eqref{eq:lips}, we deduce that
\begin{align*}
a_{\vv}(\tilde{u},\tilde{u})\geq\left(\frac{1}{\Pec}-\frac{1}{\Rey}\right)\|\tilde{u}\|^2.
\end{align*}
Therefore, taking $\Pec\in(0,\Rey)$, we get
\begin{equation}\label{eq:coer}
    \alpha:=\frac{1}{\Pec}-\frac{1}{\Rey}>0;
\end{equation}
so that $a_{\vv}$ is coercive.
Also, it is straightforward that $G$ is linear. Finally, using estimates similar to those employed above, we conclude that $G$ is continuous. Therefore, the Lax-Milgram Theorem yields the existence and uniqueness of $\tilde{u}\in\Yy$ such that $a_{\vv}(\tilde{u},w)=\langle G,w\rangle$ for every $w\in \Yy$, i.e. such that $ u =\tilde{u} + \tilde{u}_d$ satisfies Eq. \eqref{eq:weak-adr}. Since Eqs. \eqref{eq:weak-mom}-\eqref{eq:weak-div} can be solved independently of Eq. \eqref{eq:weak-adr}, the uniqueness of the pair $(\vv,p)$
satisfying Eqs. \eqref{eq:weak-mom}-\eqref{eq:weak-div} implies the uniqueness of the triplet $(\vv,p,u)$ satisfying Eqs. \eqref{eq:weak-mom} to \eqref{eq:weak-adr}. 
\end{proof}

\bigskip

We next establish qualitative properties of the scalar variable. The following maximum principle shows that suitable sign conditions on the source term and the Dirichlet data are inherited by the solution and, in particular, provides pointwise lower and upper bounds for $u$.

\bigskip

\begin{theorem}\label{thm:max}
\begin{enumerate}
\item Assume that $u_d\geq 0$ a.e. on $\Gamma_D^u$ and that $g$ satisfies
    \begin{equation}\label{eq:g-nonneg}
        \langle g,w\rangle\geq 0\quad\forall\,w\in \Yy, w\geq 0\text{ a.e. in }\Omega. 
    \end{equation}
    There exists $\tau>0$ such that if $\Pec\in(0,\Rey)$, $\vv_d$ satisfies \eqref{eq:lips}, and $(\vv,p,u)$ is a weak solution to \eqref{eq:mom}-\eqref{bc:neu} with $(\tilde{\vv},p,\tilde{u})\in \bar{\BB}_\tau\times \qq\times \Yy$, then 
    \begin{equation*}
    u\geq 0\qquad \text{a.e. in } \Omega.
    \end{equation*}
\item Assume that $u_d\leq M$ a.e. on $\Gamma_D^u$ for some constant $M>0$, and $g$ satisfies
    \begin{equation}\label{eq:g-nonpos}
        \langle g,w\rangle\leq 0\quad\forall\,w\in \Yy, w\geq 0\text{ a.e. in }\Omega. 
    \end{equation}
    There exists $\tau>0$ such that if $\Pec\in(0,\Rey)$, $\vv_d$ satisfies \eqref{eq:lips}, and $(\vv,p,u)$ is a weak solution to \eqref{eq:mom}-\eqref{bc:neu} with $(\tilde{\vv},p,\tilde{u})\in \bar{\BB}_\tau\times \qq\times \Yy$, then 
    \begin{equation*}
    u\leq \max\{0,\displaystyle\esssup_{\text{on } \Gamma_D^u}\,u_d\}\qquad \text{a.e. in } \Omega,
    \end{equation*}
    where  $\displaystyle\esssup_{\text{on } \Gamma_D^u}\,u_d := \inf\{ M\in\mathbb{R} : u_d \leq M \text{ a.e. on } \Gamma_D^u \}$.
\end{enumerate}
\end{theorem}

\begin{proof}
    Both parts are obtained by standard techniques. For the sake of 
    completeness, below we provide a proof sketch for each of them.
    \begin{enumerate}
        \item It is direct that $u^-:=\max\{-u,0\}\in\hh^1(\Omega)$, where $u=\tilde{u}+\tilde{u}_d$. Also, since $u_d\geq 0$ a.e. on $\Gamma_D^u$, it follows that $u^-=0$ a.e. on $\Gamma_D^u$. Thus $u^-\in\Yy$. Testing Eq. \eqref{eq:weak-adr} with $w=-u^-$ and using that $g$ satisfies \eqref{eq:g-nonneg}, we find that
        \begin{equation*}
            -\int_\Omega(\vv\cdot \nabla u)u^--\frac{1}{\Pec}\int_\Omega\nabla u\cdot\nabla u^--\Dam\int_\Omega uu^-\leq 0.
        \end{equation*}
        Additionally, we notice that if $u\leq 0$ then $u=-u^-$ and $\nabla u=-\nabla u^-$; and if $u\geq 0$, then $u^-=0$ and $\nabla u^-=0$. Then,
        \begin{align*}
            a_{\vv}(u^-,u^-)=\,&\int_\Omega(\vv\cdot \nabla u^-)u^-+\frac{1}{\Pec}\|u^-\|^2+\Dam|u^-|^2\\
            =\,&-\int_\Omega(\vv\cdot \nabla u)u^--\frac{1}{\Pec}\int_\Omega\nabla u\cdot\nabla u^--\Dam\int_\Omega uu^-\leq 0.
        \end{align*}
        Similar arguments to those in the previous proof yield that there exists a constant $\tau>0$ such that if $\vv_d$ satisfies \eqref{eq:lips} and $\Pec\in(0,\Rey)$, then $a_{\vv}$ is coercive with coercivity constant $\alpha$ given by \eqref{eq:coer}. Then, the inequality above implies that $u^-=0$ a.e. in $\Omega$ since $\alpha\|u^-\|^2\leq a_{\vv}(u^-,u^-)$. Thus, $u\geq 0$ a.e. in $\Omega$.
       
        \item Since $u_d$ is a.e. bounded from above on $\Gamma_D^u$, it follows that 
        \begin{equation*}
            \gamma=\max\{0,\displaystyle\esssup_{\text{on } \Gamma_D^u}\,u_d\},
        \end{equation*}
        is a well-defined nonnegative constant. Define $(u-\gamma)^+:=\max\{u-\gamma,0\}$. As before, we observe that $(u-\gamma)^+\in \hh^1(\Omega)$. Also, since $u_d\leq\gamma$ a.e.\ on $\Gamma_D^u$ by definition of $\gamma$, the trace of $(u-\gamma)^+$ vanishes on $\Gamma_D^u$. Hence  $(u-\gamma)^+\in\Yy$. Testing Eq. \eqref{eq:weak-adr} with $w=(u-\gamma)^+$ and following similar arguments to those in the previous part of the proof, we get that $\alpha\|w\|^2\leq 0$ from which follows the desired conclusion. 
    \end{enumerate}
\end{proof}

\bigskip

As an immediate consequence, in the absence of a source term, nonnegative Dirichlet data provide both lower and upper bounds for the scalar variable.

\bigskip

\begin{corollary}
    Assume that $0\leq u_d\leq M$ a.e. on $\Gamma_D^u$ for some constant $M>0$, and $g=0$. There exists $\tau>0$ such that if $\Pec\in(0,\Rey)$, $\vv_d$ satisfies \eqref{eq:lips}, and $(\vv,p,u)$ is a weak solution to \eqref{eq:mom}-\eqref{bc:neu} with $(\tilde{\vv},p,\tilde{u})\in \bar{\BB}_\tau\times \qq\times \Yy$, then 
    \begin{equation*}
    0\leq u\leq \displaystyle\esssup_{\text{on } \Gamma_D^u}\,u_d\qquad \text{a.e. in }\Omega.
    \end{equation*}
\end{corollary}

\bigskip

We conclude the analysis by establishing continuous dependence estimates for the scalar variable. More precisely, the following result quantifies the dependence of $u$ on variations of the velocity field and of the prescribed scalar boundary data. The proof follows from energy estimates similar to those employed in Theorem \ref{thm:EU}. The required smallness condition is again expressed through an inequality of the form \eqref{eq:lips}. The details are omitted to avoid repetition.

\bigskip

\begin{theorem}
    \begin{enumerate}
        \item Let $\vv_{d,1}$ and $\vv_{d,2}$ be two boundary data prescribed on $\Gamma_D^v$, and let $i\in\{1,2\}$. There exists $\tau>0$ such that if $\Pec\in(0,\Rey)$, $\vv_{d,i}$ satisfies \eqref{eq:lips}, and $(\vv_i,p_i,u_i)$ is a weak solution to \eqref{eq:mom}-\eqref{bc:neu} with   $(\tilde{\vv}_i,p_i,\tilde{u}_i)
    \in \bar{\BB}_\tau\times \qq\times \Yy$ and data $\bg$, $g$, $u_d$, and $\vv_{d,i}$, then 
        \begin{equation*}
            \|u_1-u_2\|_{\hh^1(\Omega)}\leq C\|\vv_1-\vv_2\|_{\HH^1(\Omega)}\|u_2\|_{\hh^1(\Omega)},
        \end{equation*}
        for some positive constant $C$. By symmetry, the same inequality holds with $u_2$ replaced by $u_1$ in the right-hand side.
       
        \item Let $u_{d,1}$ and $u_{d,2}$ be two boundary data prescribed on $\Gamma_D^u$, and let $i\in\{1,2\}$. There exists $\tau>0$ such that if $\Pec\in(0,\Rey)$, $\vv_d$ satisfies \eqref{eq:lips}, and $(\vv,p,u_i)$ is a weak solution to \eqref{eq:mom}-\eqref{bc:neu} with $(\tilde{\vv},p,\tilde{u}_i)\in \bar{\BB}_\tau\times \qq\times \Yy$ and data $\bg$, $g$, $u_{d,i}$, and $\vv_d$, then
        \begin{equation*}
            \|u_1-u_2\|_{\hh^1(\Omega)}\leq C\|u_{d,1}-u_{d,2}\|_{\hh^{1/2}(\Gamma_D^u)},
        \end{equation*}
        for some positive constant $C$.
    \end{enumerate}
\end{theorem}

\bigskip

We now turn our attention to the numerical approximation of the solutions to the coupled flow and transport problem \eqref{eq:mom}-\eqref{bc:neu}. In the next section, we introduce a finite element discretization of the weak formulation and describe the iterative procedure employed to solve the resulting nonlinear discrete problem.

\section{Numerical approximation}\label{sec:num} In this section, we introduce the numerical approximation of the solutions to the coupled problem \eqref{eq:mom}-\eqref{bc:neu}. Assuming that $\Omega$ is polygonal ($d=2$) or polyhedral ($d=3$), we employ a finite element discretization based on the well-known $\mathbf{P}_2\mathrm{P}_1$ Taylor-Hood elements for the velocity-pressure pair and $\mathrm{P}_2$ elements for the scalar variable; see, e.g., \cite{girault1986, Verfurth1985}. Since the applications considered in Section \ref{sec:appl} involve no volumetric source terms, we restrict the numerical formulation to the case $\bg = \mathbf{0}$ and $g = 0$. The resulting nonlinear discrete problem is then solved using Newton's method.

Here, the finite element spaces are defined by
\begin{align*}
    \XX_h =\,& \{ \ww_h \in \XX:  \ww_h|_T \in \mathbf{P}_2, \forall\, T \in {\mathcal T}_h\},\\[0.2cm]
    \qq_h =\,& \{q_h \in \qq\cap C^0(\bar{\Omega}): q_h|_T \in \mathrm{P_1}, \forall\, T \in {\mathcal T}_h \},\\[0.2cm]
    \Yy_h =\,& \left\{w_h \in \Yy: w_h|_T \in  \mathrm{P_2}, \forall\, T \in {\mathcal T}_h \right\},
\end{align*}
where $\mathrm{P}_k$ denotes the space of polynomials of degree at most $k$, $\mathcal T_h$ is a shape-regular family of triangulations of $\Omega$, and $h$ denotes the maximum element diameter.
We also assume that the triangulation $\mathcal T_h$ is compatible with the
boundary partition and that every element $T\in\mathcal T_h$ has
at least one vertex in the interior of $\Omega$. Under these assumptions, the pair
$\XX_h\times\qq_h$ satisfies a uniform discrete inf-sup condition. For
$\Gamma_o=\emptyset$, i.e., $\XX_h\subset\HH^1_0(\Omega)$ and
$\qq_h\subset\mathrm{L}^2_0(\Omega)$, this is a classical result; see, e.g.,
\cite{girault1986,Verfurth1985}. The case $|\Gamma_o|>0$, where the pressure is in the whole
of $\mathrm{L}^2(\Omega)$, is covered by the following lemma.

\bigskip

\begin{lemma}\label{Le:inf-sup-h}
Assume that $|\Gamma_o|>0$. Then there exist a constant $\beta_*>0$,
independent of $h$, such that 
\begin{equation}\label{eq:inf-sup-h}
    \inf_{\substack{q_h\in\qq_h\\ q_h\neq 0}} \,
    \sup_{\substack{\ww_h\in\XX_h\\ \ww_h\neq 0}}
    \frac{\int_\Omega q_h\nabla\cdot\ww_h}
    {|q_h|\,\|\ww_h\|}\geq\beta_*,
\end{equation}
for $h$ small enough.
\end{lemma}

\begin{proof}
We decompose the pressure into its zero-mean part, handled via classical Taylor--Hood stability, and its mean value, controlled by interpolating the field $\ww_0\in \mathbf{C}^\infty(\bar\Omega)\cap\XX$ constructed in Lemma~\ref{Le:inf-sup}, which vanishes on $\Gamma_D^v$ and satisfies $m:=\int_\Omega\nabla\cdot\ww_0>0$.

Let $\XX_{h,0}=\XX_h\cap\HH^1_0(\Omega)$ and $\qq_{h,0}=\qq_h\cap\mathrm{L}^2_0(\Omega)$. By the classical Taylor--Hood inf-sup condition (see, for instance,\cite{girault1986,Verfurth1985}), there exists $\beta_0>0$, independent of $h$, such that for every $q_0\in\qq_{h,0}$ there is $\mathbf z_h\in\XX_{h,0}$ satisfying
\begin{equation}\label{eq:TH-H10}
\|\mathbf z_h\|=|q_0|,\qquad
\int_\Omega q_0\,\nabla\cdot\mathbf z_h \ge \beta_0|q_0|^2 .
\end{equation}
Let $\ww_{0,h}=I_h\ww_0$ be the $\mathbf P_2$ Lagrange interpolant of $\ww_0$. Since $\ww_0|_{\Gamma_D^v}=\mathbf{0}$ and $\mathcal T_h$ conforms to the boundary partition, we have $\ww_{0,h}\in\XX_h$. Furthermore, the standard interpolation estimate on shape-regular meshes gives
\[
\|\ww_0-\ww_{0,h}\|\le C_I\,h\,\|\ww_0\|_{\HH^2(\Omega)},
\]
with $C_I>0$ depending only on the shape-regularity of $\mathcal T_h$. Consequently, 
$\int_\Omega\nabla\cdot\ww_{0,h}\to m$ as $h\to 0$, so for $h$ sufficiently small there exists $C_*>0$, independent of $h$, such that
\begin{equation}\label{eq:w0h}
m_h:=\int_\Omega\nabla\cdot\ww_{0,h} \ge \frac{m}{2},
\qquad \|\ww_{0,h}\|\le C_* .
\end{equation}

Now let $q_h\in\qq_h$, set $\bar q=|\Omega|^{-1}\int_\Omega q_h$ and $q_0=q_h-\bar q\in\qq_{h,0}$.
Since $\int_\Omega q_0=0$, $q_0$ and $\bar q$ are orthogonal in $L^2(\Omega)$, so that $|q_h|^2=|q_0|^2+|\Omega|\,\bar q^{\,2}$.
Taking $\mathbf z_h\in\XX_{h,0}$ from \eqref{eq:TH-H10} and defining $\ww_h=\mathbf z_h+\delta\,\bar q\,\ww_{0,h}\in\XX_h$ with $\delta>0$, we note that $\int_\Omega\nabla\cdot\mathbf z_h=0$. Using \eqref{eq:TH-H10}, \eqref{eq:w0h}, $|\nabla\cdot\ww_{0,h}|\le\sqrt{d}\,\|\ww_{0,h}\|\le\sqrt{d}\ C_*$, and Young's inequality, we obtain
\[
\begin{aligned}
\int_\Omega q_h\,\nabla\cdot\ww_h
&=\int_\Omega q_0\,\nabla\cdot\mathbf z_h
+\delta\,\bar q\int_\Omega q_0\,\nabla\cdot\ww_{0,h}
+\delta\,\bar q^{\,2}m_h\\
&\ge\beta_0|q_0|^2-\delta\sqrt d\,C_*|\bar q|\,|q_0|+\frac{\delta m}{2}\,\bar q^{\,2}\\
&\ge\frac{\beta_0}{2}|q_0|^2
+\Big(\frac{\delta m}{2}-\frac{\delta^2 d\,C_*^2}{2\beta_0}\Big)\bar q^{\,2}.
\end{aligned}
\]
Choosing $\delta=\beta_0 m/(2dC_*^2)$ yields
\[
\int_\Omega q_h\,\nabla\cdot\ww_h \ge
\min\Big\{\frac{\beta_0}{2},\frac{\delta m}{4|\Omega|}\Big\}|q_h|^2 .
\]
Finally, since $|q_0|\le|q_h|$ and $|\bar q|\le|\Omega|^{-1/2}|q_h|$, we have
\[
\|\ww_h\|\le\|\mathbf z_h\|+\delta|\bar q|\,\|\ww_{0,h}\|
\le\big(1+\delta C_*|\Omega|^{-1/2}\big)|q_h|.
\]
Combining the last two bounds gives \eqref{eq:inf-sup-h} with 
\[\beta_*=\frac{\min\{\beta_0/2,\ \delta m/(4|\Omega|)\}}{1+\delta C_*|\Omega|^{-1/2}},\] which is independent of $h$.
\end{proof}

\bigskip

From now on, we assume that the data satisfies the hypotheses given in Theorem~\ref{thm:EU}. Let $\vv_{d,h}$ and $u_{d,h}$ be suitable finite element interpolants of the prescribed boundary data $\vv_d$ and $u_d$, respectively, and let $\tilde{\vv}_{d,h}$ and $\tilde{u}_{d,h}$ be corresponding extensions to $\Omega$. We then define
$$
\tilde{\XX}_h=\XX_h+\tilde{\vv}_{d,h},
\qquad
\tilde{\Yy}_h=\Yy_h+\tilde{u}_{d,h}.
$$
In practice, explicitly constructing $\tilde{\vv}_{d,h}$ and $\tilde{u}_{d,h}$ is not required; constructing $\vv_{d,h}$ and $u_{d,h}$ suffices. The extensions $\tilde{\vv}_{d,h}$ and $\tilde{u}_{d,h}$ are assumed to satisfy
\begin{equation}\label{cond:extension}
\lim_{h\to 0}\|\tilde{\vv}_{d,h}-\tilde{\vv}_d\|_{\HH^1(\Omega)}=0,
\qquad
\lim_{h\to 0}\|\tilde{u}_{d,h}-\tilde{u}_d\|_{\hh^1(\Omega)}=0.
\end{equation}

We consider the following discrete weak formulation for the flow and transport problem \eqref{eq:mom}-\eqref{bc:neu}: Find $(\vv_h,p_h,u_h)\in \tilde{\XX}_h\times \qq_h\times \tilde{\Yy}_h$, 
such that
\begin{align}
\label{eq:dis-weak-mom}\int_\Omega(\vv_h\cdot\nabla)\vv_h\cdot\ww_h+\frac{1}{\Rey}\int_\Omega \nabla\vv_h:\nabla\ww_h-\int_\Omega p_h\nabla\cdot\ww_h=\,&0&\forall\,&\ww_h\in\XX_h,\\
\label{eq:dis-weak-div}\int_\Omega q_h\nabla\cdot\vv_h =\,&0&\forall\,&q_h\in \qq_h,\\
\label{eq:dis-weak-adr}\int_\Omega(\vv_h\cdot\nabla u_h)w_h+\frac{1}{\Pec}\int_\Omega\nabla u_h\cdot\nabla w_h+\Dam\int_\Omega u_hw_h=\,&0&\forall\,&w_h\in \Yy_h.
\end{align}

\bigskip

We first address the solvability of the discrete flow problem and the convergence of the velocity-pressure pair. The next result follows from arguments similar to those in
\cite{BrRaRi1980,gunzburger1983}. Since the techniques involved are standard, we omit the proof.

\bigskip

\begin{theorem}\label{thm:dis-VP}
Let $(\vv,p)$ be the solution of \eqref{eq:weak-mom}--\eqref{eq:weak-div}. Assuming that \eqref{cond:extension} holds, for $h$ small enough, there exists a solution $(\vv_h,p_h)$ of \eqref{eq:dis-weak-mom}--\eqref{eq:dis-weak-div}. This solution is unique in a sufficiently small neighborhood of $(\vv,p)$ in $\HH^1(\Omega)\times\mathrm{L}^2(\Omega)$ and satisfies the following error estimate:
$$
\|\vv-\vv_h\|_{\bH^1(\Omega)} + \|p-p_h\|_{\mathrm{L}^2(\Omega)} \leq C (\inf_{\ww \in \tilde{\XX}_h}\|\vv-\ww\|_{\bH^1(\Omega)}  
+ \inf_{q \in \qq_h} \|p-q\|_{\mathrm{L}^2(\Omega)}),
$$
for some constant $C>0$ independent of $h$.
\end{theorem}

\bigskip

We next establish the unique solvability of the discrete transport problem \eqref{eq:dis-weak-adr} and derive an error estimate for the scalar variable that accounts for the approximation of the velocity field. We first define the constants involved in the estimate. Let
\[C_3=C_P\tau+C_E\|\vv_d\|_{\HH^{1/2}(\Gamma_D^v)},\qquad
C_4=1+2C_p^2\Pec M,
\]
where
\[\begin{aligned}
M=\,&\max\left\{C_N\left(\alpha^{-1}\rho C_p +C_e\right)\|u_d\|_{\hh^{1/2}(\Gamma_D^u)},\frac{1}{2C_p^2\Pec}+\frac{1}{\Pec}+\Dam\right\},\\[0.2cm]
\rho=\,&C_NC_pC_e(C_P\tau+C_E\|\vv_d\|_{\HH^{1/2}(\Gamma_D^v)})+
\frac{C_e}{\Pec}+
C_pC_e\Dam.
\end{aligned}
\]

\begin{theorem}\label{thm:dis-U}
Under the assumptions of Theorem~\ref{thm:dis-VP}, let $(\vv,p,u)$ be the continuous solution of \eqref{eq:weak-mom}-\eqref{eq:weak-adr} and $(\vv_h,p_h)$ be the discrete velocity-pressure pair solution of \eqref{eq:dis-weak-mom}-\eqref{eq:dis-weak-div}. If $\tau>0$, $h>0$, and $\|\vv_d\|_{\HH^{1/2}(\Gamma_D^v)}$ are sufficiently small so that
\begin{equation}\label{cond:small-vel}
  C_3+\|\vv-\vv_h\|_{\HH^1(\Omega)} <\dfrac{1}{2C_NC_p^2\Pec},
\end{equation}
then \eqref{eq:dis-weak-adr} admits a unique solution $u_h\in\tilde{\Yy}_h$ satisfying
\begin{equation}\label{eq:error-u}
     \|u-u_h\|_{\hh^1(\Omega)}\leq C_4\left(\|\vv-\vv_h\|_{\HH^1(\Omega)}+\inf_{w_h\in\tilde{\Yy}_h}\|u-w_h\|_{\hh^1(\Omega)}\right).
\end{equation}
\end{theorem}

\bigskip

\begin{proof}
 Let $a_\vv$ be the bilinear form defined by \eqref{eq:a}, extended to $\hh^1(\Omega)\times \hh^1(\Omega)$, and let $a_{\vv_h}$ be the analogous form, with $\vv_h$ in the place of $\vv$. 

Note that, under the hypotheses of Theorem~\ref{thm:dis-VP}, the assumption \eqref{cond:extension} and the properties of the Taylor-Hood elements, it follows that the discrete velocity $\vv_h$ converges to $\vv$ in $\HH^1(\Omega)$ as $h\to 0$; hence, condition \eqref{cond:small-vel}  holds provided that $\tau$, $\|\vv_d\|_{\HH^{1/2}(\Gamma_D^v)}$, and $h$ are sufficiently small. In particular, this condition ensures the coercivity of the discrete bilinear form $a_{\vv_h}$ on $\Yy_h$, which guarantees the existence and uniqueness of $u_h \in \tilde{\Yy}_h$ by the Lax--Milgram lemma. 
 
Since $u$ and $u_h$ satisfy Eqs. \eqref{eq:weak-adr} and \eqref{eq:dis-weak-adr}, respectively, we note that
 \begin{equation}\label{eq:ah}
  a_\vv  (u  ,w  ) = 0,\quad \forall\,w  \in\Yy,\quad\text{and}\quad
  a_{\vv_h}(u_h,w_h) = 0,\quad\forall\,w_h\in\Yy_h.
 \end{equation}
In particular, since $\Yy_h\subset\Yy$, we notice that
 \begin{equation}\label{eq:ah-bis}
  a_\vv(u,w_h)=0,\quad\forall\,w_h\in\Yy_h.
 \end{equation}

 Consider $w_h\in\tilde{\Yy}_h$, and define $e_h=u_h-w_h\in\Yy_h$. From the second identity in \eqref{eq:ah} and \eqref{eq:ah-bis}, we observe that $a_{\vv_h}(u_h,e_h)=0$ and $a_\vv(u,e_h)=0$. Then, the following identity holds:
  \begin{equation}\label{eq:err-eq}
  a_{\vv_h}(e_h,e_h)
  = a_\vv(u,e_h)-a_{\vv_h}(u,e_h)+a_{\vv_h}(u-w_h,\,e_h).
 \end{equation}

 Next, we will derive upper and lower bounds for $a_{\vv_h}(e_h,e_h)$, from which we will then deduce the desired error bound for $u$. We begin by the upper bound. To this end, we first notice that $\|\tilde{u}\|\leq\|G\|_{\Yy'}/\alpha$,
by the Lax-Milgram Theorem, where $G$ is given by \eqref{eq:G} and $\alpha$ as in \eqref{eq:coer}.   Also, similar estimation techniques to those employed before give that $\|G\|_{\Yy'}\leq\rho\|u_d\|_{\hh^{1/2}(\Gamma_D^u)}$ and therefore, 
$\|\tilde{u}\|\leq\alpha^{-1}\rho\|u_d\|_{\hh^{1/2}(\Gamma_D^u)}$.
Then, the first two terms in \eqref{eq:err-eq} can be bounded as
 \begin{align*}
 |a_\vv(u,e_h)-a_{\vv_h}(u,e_h)|
  \leq\,& C_N\|\vv-\vv_h\|_{\bH^1(\Omega)}\|u\|_{\hh^1(\Omega)}\|e_h\|_{\hh^1(\Omega)}\\[0.2cm]
  \leq\,& C_N(\alpha^{-1}\rho C_p +C_e)\|u_d\|_{\hh^{1/2}(\Gamma_D^u)}\|\vv-\vv_h\|_{\bH^1(\Omega)}\|e_h\|_{\hh^1(\Omega)},
 \end{align*}
 since $\|u\|_{\hh^1(\Omega)}\leq \|\tilde{u}\|_{\hh^1(\Omega)}+\|\tilde{u}_d\|_{\hh^1(\Omega)}$, whereas the last term in \eqref{eq:err-eq} satisfies

 \begin{align*}
  |a_{\vv_h}(u-w_h,\,e_h)|
  \leq\,& \left(C_N\|\vv_h\|_{\bH^1(\Omega)}+\frac{1}{\Pec}+\Dam\right)\|u-w_h\|_{\hh^1(\Omega)}\|e_h\|_{\hh^1(\Omega)}\\[0.2cm]
  \leq\,&\left(\frac{1}{2C_p^2\Pec}+\frac{1}{\Pec}+\Dam\right)\|u-w_h\|_{\hh^1(\Omega)}\|e_h\|_{\hh^1(\Omega)},
 \end{align*}
since 
 \[\begin{aligned}
\|\vv_h\|_{\bH^1(\Omega)}\leq\,&\|\vv\|_{\bH^1(\Omega)}+\|\vv-\vv_h\|_{\bH^1(\Omega)}\leq\|\tilde{\vv}\|_{\bH^1(\Omega)}+\|\tilde{\vv}_d\|_{\HH^1(\Omega)}+\|\vv-\vv_h\|_{\bH^1(\Omega)}\\[0.2cm]
\leq\,&C_P\tau+C_E\|\vv_d\|_{\HH^{1/2}(\Gamma_D^v)}+\|\vv-\vv_h\|_{\HH^1(\Omega)}=C_3+\|\vv-\vv_h\|_{\HH^1(\Omega)},
\end{aligned}\]
 and we use \eqref{cond:small-vel}. 

 Therefore,
 \begin{equation}\label{eq:upper-bound}
   a_{\vv_h}(e_h,e_h)\leq\,M
   \left(\|\vv-\vv_h\|_{\bH^1(\Omega)}+\|u-w_h\|_{\hh^1(\Omega)}\right)\|e_h\|_{\hh^1(\Omega)}.
 \end{equation}
  
For the lower bound, notice that
 \begin{align*}
  a_{\vv_h}(e_h,e_h)
  =\,& \frac{1}{\Pec}\|\nabla e_h\|^2_{\mathrm{L}^2(\Omega)}
     + \Dam\|e_h\|^2_{\mathrm{L}^2(\Omega)}
     + \int_\Omega (\vv_h\cdot\nabla e_h)\,e_h\\
 \geq\,& \left(\frac{1}{\Pec C_p^2}
 -C_N\|\vv_h\|_{\bH^1(\Omega)}\right)\|e_h\|^2_{\hh^1(\Omega)},
 \end{align*}
 since $\Dam\|e_h\|^2_{\mathrm{L}^2(\Omega)}\geq 0$ and 
 $\|\nabla e_h\|^2_{\mathrm{L}^2(\Omega)}\geq C_p^{-2}\|e_h\|^2_{\hh^1(\Omega)}$. 
 
 Applying again the upper bound for $\|\vv_h\|_{\HH^1(\Omega)}$ obtained above, and \eqref{cond:small-vel}, we obtain 
  \begin{equation}\label{eq:lower-bound}
    a_{\vv_h}(e_h,e_h)\geq \frac{1}{2C_p^2\Pec}\|e_h\|^2_{\hh^1(\Omega)}.
 \end{equation}

 Combining \eqref{eq:upper-bound} and \eqref{eq:lower-bound}, we find that
 \begin{equation*}
 \|e_h\|_{\hh^1(\Omega)}\leq 
 2C^2_pM\Pec\left(\|\vv-\vv_h\|_{\bH^1(\Omega)}+\|u-w_h\|_{\hh^1(\Omega)}\right).
 \end{equation*}
This estimation together with
\[\|u-u_h\|_{\hh^1(\Omega)}\leq \|u-w_h\|_{\hh^1(\Omega)}+\|e_h\|_{\hh^1(\Omega)}\]
gives

 \begin{equation*}
\|u-u_h\|_{\hh^1(\Omega)}\leq 
 C_4\left(\|\vv-\vv_h\|_{\bH^1(\Omega)}+\|u-w_h\|_{\hh^1(\Omega)}\right).
 \end{equation*}
Now \eqref{eq:error-u} follows by taking the infimum over $w_h\in\tilde{\Yy}_h$. 
 \end{proof}

\bigskip

\begin{corollary}\label{cor:total-error}
Under the hypotheses of Theorems~\ref{thm:dis-VP} and~\ref{thm:dis-U}, suppose further that the exact solution of \eqref{eq:weak-mom}-\eqref{eq:weak-adr} satisfies the additional regularity
\begin{equation*}
    (\vv, p, u) \in \HH^{1+s}(\Omega) \times \mathrm{H}^s(\Omega) \times \hh^{1+s}(\Omega)
\end{equation*}
for some $s > 0$, and that the boundary data approximations $\vv_{d,h}$ and $u_{d,h}$ satisfy optimal interpolation bounds on $\Gamma_D^v$ and $\Gamma_D^u$, respectively. Then, there exists a constant $C > 0$, independent of $h$, such that
\begin{multline*}
    \|\vv-\vv_h\|_{\HH^1(\Omega)} + \|p-p_h\|_{\mathrm{L}^2(\Omega)} + \|u-u_h\|_{\hh^1(\Omega)}\\[0.2cm]
    \leq C h^{\min\{s, 2\}} \left( \|\vv\|_{\HH^{1+s}(\Omega)} + \|p\|_{\mathrm{H}^s(\Omega)} + \|u\|_{\hh^{1+s}(\Omega)} \right).
\end{multline*}
In particular, if $s \geq 2$, the discrete scheme achieves the optimal second-order convergence rate $\mathcal{O}(h^2)$.
\end{corollary}

\begin{proof} Throughout this proof, $C$ denotes a positive constant independent of $h$, whose numerical value may vary from one occurrence to another. Combining the error estimates from Theorems~\ref{thm:dis-VP} and~\ref{thm:dis-U}, we directly obtain the quasi-optimal bound
\begin{multline*}
    \|\vv-\vv_h\|_{\HH^1(\Omega)} + \|p-p_h\|_{\mathrm{L}^2(\Omega)} + \|u-u_h\|_{\hh^1(\Omega)}\\[0.2cm]
    \leq C \left( \inf_{\ww_h \in \tilde{\XX}_h}\|\vv-\ww_h\|_{\HH^1(\Omega)} + \inf_{q_h \in \qq_h} \|p-q_h\|_{\mathrm{L}^2(\Omega)} + \inf_{w_h \in \tilde{\Yy}_h}\|u-w_h\|_{\hh^1(\Omega)} \right).
\end{multline*}
 
To bound the best-approximation terms for the $\mathbf{P}_2\mathrm{P}_1$--$\mathrm{P}_2$ finite element spaces, let $I_h:\mathrm{H}^\sigma(\Omega)\to \mathrm{P}_k(\mathcal T_h)\cap \mathrm{H}^1(\Omega)$ denote the Scott--Zhang interpolator with $k\in \{1,2\}$ \cite{SZ1990}. 
For all $T\in\mathcal T_h$, the following fractional-order estimate holds (see \cite[inequality (4.3)]{SZ1990} and \cite{Ciarlet2013}):
\begin{equation}\label{estimate_interp_frac}
    \|\varphi-I_h\varphi\|_{\mathrm{H}^{r}(T)}\leq 
    C  h_T^{\sigma-r}\|\varphi\|_{\mathrm{H}^{\sigma}(\omega_T)}, \qquad \forall \varphi\in \mathrm{H}^{\sigma}(\Omega)
\end{equation}
with $0\leq r \leq \sigma \leq k+1$, $\sigma > \frac{1}{2}$,  $r \in \{0,1\}$, and $\omega_T := \bigcup \{ T' \in \mathcal{T}_h : \overline{T'} \cap \overline{T} \neq \emptyset \}$ 
denoting the patch of elements sharing at least one vertex with $T$.

Moreover, if $\mathbf{I}_h:\HH^\sigma(\Omega)\to \mathbf{P}_k(\mathcal{T}_h)\cap\HH^1(\Omega)$ denotes the Scott-Zhang interpolator applied componentwise, and 
$\ww \in \HH^{\sigma}(\Omega) \cap \HH^1_{\Gamma_D^v}(\Omega)$ with $\sigma \geq 1$, then $\mathbf{I}_h \ww \in \mathbf{P}_k(\mathcal T_h) \cap \HH^1_{\Gamma_D^v}(\Omega)$. In particular,
$(\mathbf{I}_h\vv)|_{\Gamma_D^v} = \vv_{d,h}$ and $(I_h u)|_{\Gamma_D^u} = u_{d,h}$ when the discrete boundary data are defined via Scott--Zhang interpolation, so that $\mathbf{I}_h\vv \in \tilde{\XX}_h$ 
and $I_h u \in \tilde{\Yy}_h$.

Applying \eqref{estimate_interp_frac} with $k=2$, $r=1$, and $\sigma = 1 + \min\{s,2\} > 1$ 
(note that $1 < \sigma \leq 3$) to $\vv \in \HH^{1+s}(\Omega)$ and $u \in \hh^{1+s}(\Omega)$, summing over all $T \in \mathcal{T}_h$, and using the finite overlap of the patches $\omega_T$, we obtain
\begin{equation*}
    \|\vv - 
    \mathbf{I}_h\vv
    \|_{\HH^1(\Omega)} \leq C h^{\min\{s,2\}} \|\vv\|_{\HH^{1+s}(\Omega)}, \qquad 
    \|u - I_h u\|_{\hh^1(\Omega)} \leq C h^{\min\{s,2\}} \|u\|_{\hh^{1+s}(\Omega)}.
\end{equation*}
For the pressure $p \in \mathrm{H}^s(\Omega)$ with $s > 0$, we use the $\mathrm{L}^2(\Omega)$-orthogonal projection $\Pi_h : \mathrm{L}^2(\Omega) \to \qq_h$, yielding
\begin{equation*}
    \|p - \Pi_h p\|_{\mathrm{L}^2(\Omega)} \leq C h^{\min\{s,2\}} \|p\|_{\mathrm{H}^s(\Omega)}.
\end{equation*}
Substituting $\ww_h = \mathbf{I}_h\vv$, $q_h = \Pi_h p$, and $w_h = I_h u$ into the quasi-optimal bound yields the desired estimate.
\end{proof}

Following the approach in \cite{john2016}, we introduce the following nonlinear operator to formulate the nonlinear discrete problem given by Eqs. \eqref{eq:dis-weak-mom}-\eqref{eq:dis-weak-adr} in a form suitable for the application of Newton's method,
\begin{equation*}
F:(\tilde{\XX}_h\times \qq_h \times \tilde{\Yy}_h)\times\left(  \XX_h\times \qq_h \times \Yy_h\right)\to\mathbb{R},
\end{equation*}
defined by 
\begin{multline*}
    F((\vv_h,p_h,u_h);(\ww_h,q_h,w_h)) =  \int_\Omega (\vv_h\cdot\nabla)\vv_h\cdot\ww_h + \frac{1}{\mathrm{Re}}\int_\Omega \nabla\vv_h:\nabla\ww_h-\int_\Omega p_h\nabla\cdot\ww_h\\
    +\int_\Omega q_h\nabla\cdot\vv_h+ \int_\Omega (\vv_h\cdot\nabla u_h )w_h + \frac{1}    {\mathrm{Pe}}\int_\Omega\nabla u_h\cdot\nabla w_h + \Dam \int_\Omega u_hw_h. 
\end{multline*}
Then, the discrete weak formulation is equivalent to finding $(\vv_h,p_h,u_h) \in\tilde{\XX}_h\times \qq_h \times \tilde{\Yy}_h$ such that 
\begin{equation}\label{eq}
F((\vv_h,p_h,u_h);(\ww_h,q_h,w_h))=0, \qquad \forall\, (\ww_h,q_h,w_h)\in \XX_h\times \qq_h \times \Yy_h.
\end{equation}

We employ a Newton iterative method to solve Eq. \eqref{eq}, as described below. For simplicity, we denote $F((\vv_h,p_h,u_h);\,\cdot\,)$ simply as $F(\vv_h,p_h,u_h)$.

\medskip

\begin{algorithm}[H]
\LinesNumberedHidden{
\SetNlSty{}{}{}
\KwIn{Initial value $(\vv^0_h, p^0_h, u^0_h) \in \tilde{\XX}_h \times \qq_h \times \tilde{\Yy}_h$, tolerance $\varepsilon$}
\KwOut{Sequence $(\vv_h^{n}, p_h^{n}, u_h^{n})$ approximating the solution}

\textbf{Initialization:} Set $n = 0$ and $(\vv_h^0, p_h^0, u_h^0)$\;

\Repeat{$\|(\delta\vv_h^{n-1},\delta p_h^{n-1},\delta u_h^{n-1})\|<\varepsilon$}{
    Compute the Newton update $(\delta\vv_h^n, \delta p_h^n, \delta u_h^n)$ by solving
    \[
    DF(\vv_h^n, p_h^n, u_h^n)
    (\delta\vv_h^n,\delta p_h^n,\delta u_h^n)
    = -F(\vv_h^n, p_h^n, u_h^n),
    \]
    where $DF$ is the Jacobian of $F$ given by
    \[    
    \begin{aligned}
    &DF(\vv,p,u)[(\delta\vv,\delta p,\delta u);(\ww,q,w)] = 
        \int_\Omega (\delta\vv \cdot \nabla) \vv \cdot \ww 
        + \int_\Omega (\vv \cdot \nabla) \delta\vv \cdot \ww\\
        &\qquad\qquad+ \frac{1}{\mathrm{Re}} \int_\Omega \nabla \delta\vv : \nabla \ww 
        - \int_\Omega \delta p\nabla \cdot \ww
        + \int_\Omega q \nabla \cdot \delta\vv\\
        &\qquad\qquad+ \int_\Omega (\delta\vv \cdot \nabla u) w 
        + \int_\Omega (\vv \cdot \nabla \delta u) w
        + \frac{1}{\mathrm{Pe}} \int_\Omega \nabla \delta u \cdot \nabla w
        + \mathrm{Da} \int_\Omega (\delta u)w
    \end{aligned}
    \]
    Update the solution:
    \[
    (\vv_h^{n+1}, p_h^{n+1}, u_h^{n+1}) = (\vv_h^n, p_h^n, u_h^n) + (\delta\vv_h^n, \delta p_h^n, \delta u_h^n)
    \]

    Increment $n \gets n+1$\;
}
\caption{Newton iterative scheme for $(\vv_h, p_h, u_h)$}\label{algorithm}}
\end{algorithm}

\bigskip

We now turn to the application of the numerical framework introduced above to indoor radon transport under different ventilation strategies.

\section{Application to radon ventilation}\label{sec:appl} We now apply the general framework developed in the previous sections to the study of indoor radon mitigation by ventilation. Since prolonged exposure to elevated radon concentrations is associated with an increased risk of lung cancer \cite{Darby2005,WHO2009,Turner2011,Rodriguez2018}, international organizations recommend maintaining indoor radon levels as low as reasonably achievable. The World Health Organization (WHO) recommends a reference level of $100\,\mathrm{Bq/m^3}$, whereas the International Commission on Radiological Protection (ICRP) recommends an upper reference level of $300\,\mathrm{Bq/m^3}$ for dwellings, see \cite{WHO2009,ICRP2010,Harrison2020}. These values will be used below as reference levels when assessing the effectiveness of the ventilation strategies considered in our numerical experiments.

Several preventive and mitigation measures have been proposed to reduce indoor radon exposure, including structural interventions aimed at limiting radon entry and different forms of natural and mechanical ventilation; see, for example, \cite{Groves2006,Khan2019,Baltrocchi2023,Kouroukla2024}. In particular, ventilation is recognized as an effective and relatively simple strategy for reducing indoor radon concentrations by promoting the replacement of high-radon 
indoor air. Mathematical modeling and numerical simulation provide useful tools for investigating the resulting airflow and radon transport and for comparing alternative ventilation configurations; see, among others, \cite{Reddy1991,Andersen2001,McGrath2021,Xie2021,Wang2022-,Wang2022,Chen2025}.

Our analysis is motivated by an empirical case study from a semi-arid, temperate region of Argentina (southern South America). The reference room is located on the ground floor of a two-story house with a total floor area exceeding $120\,\mathrm{m^2}$.
The walls consist of hollow bricks with cement plaster and paint, and the floors have well-preserved surface claddings. Field measurements of radon exhalation from nearby natural soil yielded concentrations of approximately $1100\,\mathrm{Bq/m^3}$ (Oriolo, pers. comm.), while a year-long indoor radon measurement performed in the room, ventilated by an air exchanger, gave an average concentration of $304\,\mathrm{Bq/m^3}$.
These relatively high values have been associated with the presence of a fault zone beneath the house; see \cite{Ozan2025}.

Our goal is to compare several ventilation strategies aimed at reducing indoor radon concentration under these conditions. To this end, we consider configurations involving supply fans, exhaust fans, air exchangers, and passive air vents, with the ventilation devices located at different heights on the same wall. The mathematical model is inspired by the characteristics of the reference room but is intended to provide a more general framework for comparing the effects of different ventilation mechanisms.

Based on the reference setting and on commonly employed ventilation mechanisms, we consider the five configurations summarized in Table \ref{tab_cases}.

\begin{table}[h!]
\centering
\renewcommand{\arraystretch}{1.5} 
\setlength{\tabcolsep}{4pt} 
\begin{tabular}{lccccc}
\hline
Wall part & Case 1 & Case 2 & Case 3 & Case 4 & Case 5 \\
\hline
Upper part & Supply fan & Supply fan & Air vent & Air exchanger & Air exchanger \\
Lower part & Exhaust fan & Air vent & Exhaust fan & -- & Air vent \\
\hline
\end{tabular}
\caption{Configuration of the ventilation strategies for each case.}
\label{tab_cases}
\end{table}

Since the reference room is in contact with the underlying soil only through its floor, we assume that radon enters the room primarily through this boundary part. Moreover, under conditions of weak ventilation and limited air mixing, higher radon concentrations may develop near the lower part of the room. This motivates the inclusion of ventilation devices close to the floor in several of the configurations considered below.

Passive air vents are modeled through the do-nothing boundary condition \eqref{bc:don}. This choice allows the direction and magnitude of the airflow through a passive opening to be determined as part of the solution, rather than prescribed in advance. It is therefore particularly convenient for comparing configurations in which the same opening may act as either an inlet or an outlet depending on the surrounding ventilation mechanisms. The condition also arises naturally from the variational formulation of the Navier–Stokes equations and is straightforward to implement within the Finite Element framework considered here. Over the past two decades, do-nothing-type boundary conditions have been extensively used in the analysis and numerical simulation of incompressible flows; see, for example, \cite{BeKu2012-a,FeNe2013,BrMu2014,BeKu2016,KrNe2018,BeEtAl2018,CeHuRa2023}.

We next describe the mathematical model associated with these ventilation strategies and specify the corresponding boundary conditions.

\subsection{Mathematical models}
The modeling approach is based on the assumption that radon diffuses in air, is transported by airflow through advection, and undergoes natural radioactive decay.  We consider steady-state conditions for both the airflow and the radon concentration in order to compare the long-term performance of the ventilation strategies.
Finally, we assume that the indoor temperature is uniform and constant throughout the room, so that buoyancy effects are neglected and the physical properties of air and radon are treated as constant. For the configurations involving passive air vents (Cases 2, 3, and 5), we assume thermal equilibrium between indoor and outdoor air, while in Cases 1 and 4 the supply system is assumed to include a heat exchanger that restores the temperature of the incoming air. We formulate the model in dimensionless form to characterize the relative importance of the governing physical processes. Accordingly, the indoor radon concentration $u$ is governed by the advection-diffusion-reaction equation \eqref{eq:adr}, where the fluid velocity $\vv$ is determined by the steady incompressible Navier-Stokes equations \eqref{eq:mom}-\eqref{eq:div}, along with the fluid kinematic pressure $p$. 

The dimensionless parameters $\Rey$, $\Pec$, and $\Dam$ are the Reynolds, P\'eclet, and Damk\"ohler numbers, defined by 
\begin{equation*}
\Rey=\frac{V_*L_*}{\nu},\qquad
\Pec=\frac{V_*L_*}{\delta},\qquad
\Dam= \frac{L_* \lambda}{V_*},
\end{equation*}
where $L_*$ is a reference length, $V_*$ is a reference velocity, $\nu>0$ is the air kinematic viscosity, $\delta>0$ is the radon diffusivity, and $\lambda>0$ is the radon decay constant. These dimensionless numbers characterize the relative importance of the physical mechanisms involved in the model. The Reynolds number measures the ratio between inertial and viscous effects in the airflow, while the P\'eclet number compares advective and diffusive radon transport. Finally, the Damköhler number compares the characteristic transport and radioactive-decay time scales.

We now turn to the treatment of boundary conditions within our model. The air exchanger considered in this work is inspired by the system installed in the experimental room taken as reference. It consists of two concentric fans: the inner fan supplies air to the room, while the outer one exhausts it. Then, in the general framework described below, we treat them as a single, integrated supply-and-exhaust unit. 

\begin{figure}[h!]
\centering
\begin{subfigure}[b]{0.28\linewidth}
\begin{tikzpicture}[scale=0.8,>=stealth]
\definecolor{outlet}{RGB}{0,180,200}  
\definecolor{inlet}{RGB}{220,0,0}   
\draw[line width=1pt] (0,0) rectangle (4,3);
\node at (0.5,2.5) {$\Omega$};
\draw[inlet, line width=1.5pt] (4,0.3) -- (4,0.7);
\draw[inlet, very thick, dashed, ->] (4,0.5) -- (4.4,0.5);
\draw[outlet, line width=1.5pt] (4,2.4) -- (4,2.8);
\draw[outlet, very thick, dashed, ->] (4,2.6) -- (3.6,2.6);
\end{tikzpicture}
\caption{Case 1}
\end{subfigure}
\hfill
\begin{subfigure}[b]{0.28\linewidth}
\begin{tikzpicture}[scale=0.8,>=stealth]
\definecolor{inlet}{RGB}{0,180,0}  
\definecolor{outlet}{RGB}{0,180,200}   
\draw[line width=1pt] (0,0) rectangle (4,3);
\node at (0.5,2.5) {\small $\Omega$};
\draw[inlet, line width=1.5pt] (4,0.3) -- (4,0.7);
\draw[outlet, line width=1.5pt] (4,2.4) -- (4,2.8);
\draw[outlet, very thick, dashed, ->] (4,2.6) -- (3.6,2.6);
\end{tikzpicture}
\caption{Case 2}
\end{subfigure}
\hfill
\begin{subfigure}[b]{0.28\linewidth}
\begin{tikzpicture}[scale=0.8,>=stealth]
\definecolor{outlet}{RGB}{0,180,0}  
\definecolor{inlet}{RGB}{220,0,0}   
\draw[line width=1pt] (0,0) rectangle (4,3);
\node at (0.5,2.5) {\small $\Omega$};
\draw[inlet, line width=1.5pt] (4,0.3) -- (4,0.7);
\draw[inlet, very thick, dashed, ->] (4,0.5) -- (4.4,0.5);
\draw[outlet, line width=1.5pt] (4,2.4) -- (4,2.8);
\end{tikzpicture}
\caption{Case 3}
\end{subfigure}

\vspace{0.5cm}

\begin{subfigure}[b]{0.28\linewidth}
\begin{tikzpicture}[scale=0.8,>=stealth]
\definecolor{outlet}{RGB}{0,180,200}  
\definecolor{inlet}{RGB}{220,0,0}   
\draw[line width=1pt] (0,0) rectangle (4,3);
\node at (0.5,2.5) {\small $\Omega$};
\draw[inlet, line width=1.5pt] (4,2.5) -- (4,2.8);
\draw[inlet, line width=1.5pt] (4,1.8) -- (4,2.1);
\draw[outlet, line width=1.5pt] (4,2.1) -- (4,2.5);
\draw[outlet, very thick, dashed, ->] (4,2.3) -- (3.6,2.3);
\draw[inlet, very thick, dashed, ->] (4,2.65) -- (4.4,2.65);
\draw[inlet, very thick, dashed, ->] (4,1.95) -- (4.4,1.95);
\end{tikzpicture}
\caption{Case 4}
\end{subfigure}
\hfill
\begin{subfigure}[b]{0.28\linewidth}
\begin{tikzpicture}[scale=0.8,>=stealth]
\definecolor{outlet}{RGB}{0,180,200}  
\definecolor{inlet}{RGB}{220,0,0}
\definecolor{free}{RGB}{0,180,0}  
\draw[line width=1pt] (0,0) rectangle (4,3);
\node at (0.5,2.5) {\small $\Omega$};
\draw[inlet, line width=1.5pt] (4,2.5) -- (4,2.8);
\draw[inlet, line width=1.5pt] (4,1.8) -- (4,2.1);
\draw[free, line width=1.5pt] (4,0.3) -- (4,0.7);
\draw[outlet, line width=1.5pt] (4,2.1) -- (4,2.5);
\draw[outlet, very thick, dashed, ->] (4,2.3) -- (3.6,2.3);
\draw[inlet, very thick, dashed, ->] (4,2.65) -- (4.4,2.65);
\draw[inlet, very thick, dashed, ->] (4,1.95) -- (4.4,1.95);
\end{tikzpicture}
\caption{Case 5}
\end{subfigure}
\hfill
\begin{subfigure}[b]{0.28\linewidth}
\begin{tikzpicture}[scale=0.7]
\definecolor{outlet}{RGB}{0,180,200}  
\definecolor{inlet}{RGB}{220,0,0}
\definecolor{free}{RGB}{0,180,0}  
 centrar verticalmente
\begin{scope}[yshift=0.7cm]
\draw[line width=1pt] (0,0) -- (0.5,0);
\node[right] at (0.6,0) {$\Gamma_w \cup \Gamma_f$};
\draw[outlet, line width=1.2pt] (0,-0.5) -- (0.5,-0.5);
\node[right] at (0.6,-0.5) {$\Gamma_s$};
\draw[inlet, line width=1.2pt] (0,-1) -- (0.5,-1);
\node[right] at (0.6,-1) {$\Gamma_e$};
\draw[free, line width=1.2pt] (0,-1.5) -- (0.5,-1.5);
\node[right] at (0.6,-1.5) {$\Gamma_v$};
\end{scope}
\end{tikzpicture}
\caption*{}
\end{subfigure}

\caption{Boundary partitions for each ventilation strategy in a two-dimensional setting; see Table \ref{tab_cases}}
\label{fig:room_sections}
\end{figure}
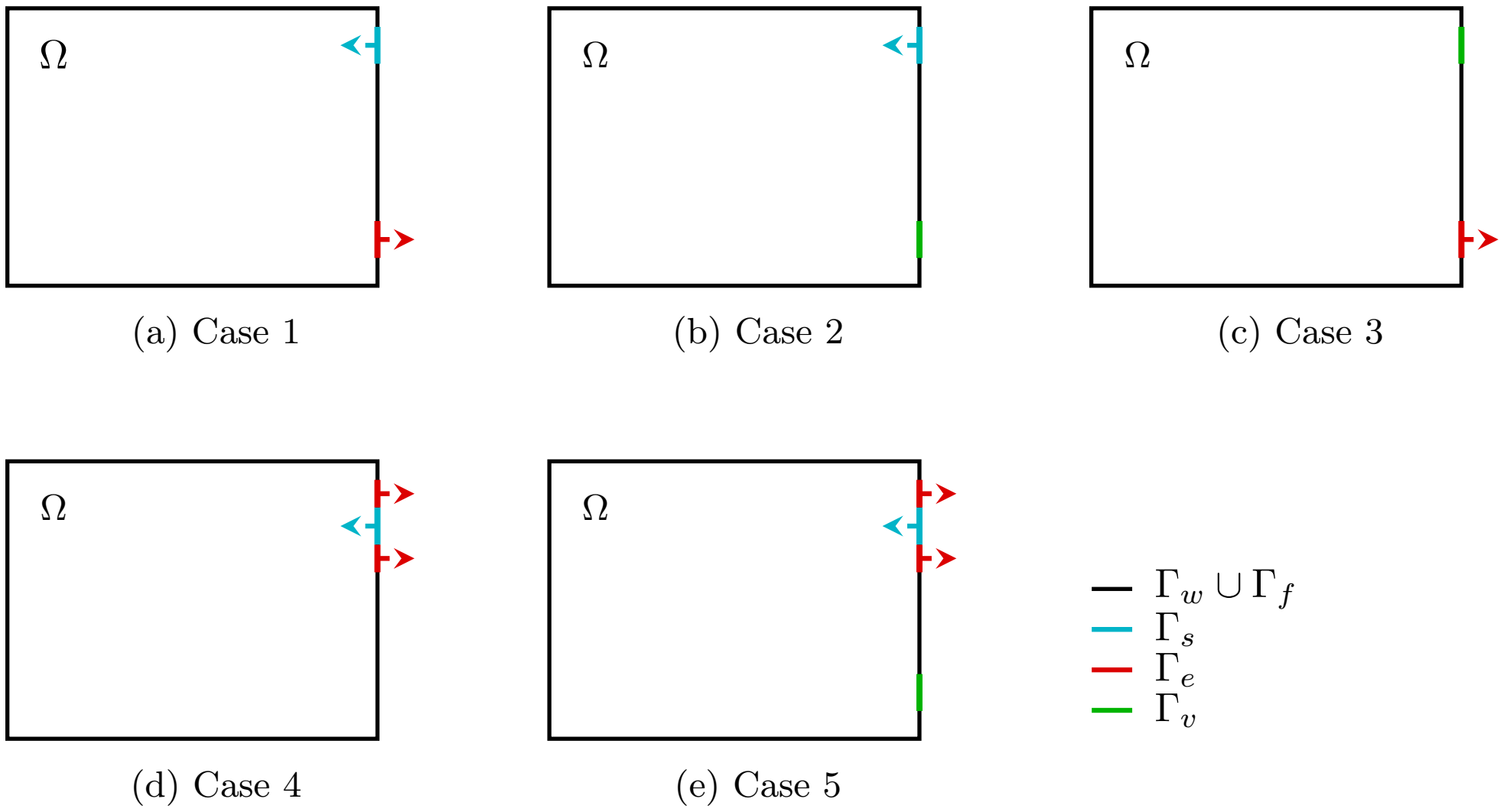

To define the boundary conditions, we introduce the following notation: Let $\Gamma_s$ and $\Gamma_e$ be the boundary parts containing a supply fan and an exhaust fan, respectively. Also, let $\Gamma_v$ be the boundary part where the fluid flows freely through a vent. Finally, let $\Gamma_f$ be the floor, and $\Gamma_w$ be the union of the ceiling and the wall portions that do not include fans or vents. The boundary partitions associated with Cases 1 to 5 are summarized in Table \ref{tab_bdry-partitions}. Also, Fig. \ref{fig:room_sections} illustrates a two-dimensional setting corresponding to a vertical cross-section, still denoted by $\Omega$, of a three-dimensional room.

\begin{table}[h!]
\centering
\renewcommand{\arraystretch}{1.5} 
\setlength{\tabcolsep}{4pt} 
\begin{tabular}{l|cccc}
\hline
 & Cases 1 \& 4 & Case 2 & Case 3 & Case 5 \\
\hline
\makecell[l]{Boundary \\ partition} & $\{\Gamma_e,\Gamma_s,\Gamma_w,\Gamma_f\}$ 
                                   & $\{\Gamma_v,\Gamma_s,\Gamma_w,\Gamma_f\}$ 
                                   & $\{\Gamma_v,\Gamma_e,\Gamma_w,\Gamma_f\}$ 
                                   & $\{\Gamma_v,\Gamma_e,\Gamma_s,\Gamma_w,\Gamma_f\}$ \\
\hline
\end{tabular}
\caption{Boundary partitions for each ventilation strategy; see Table \ref{tab_cases}}
\label{tab_bdry-partitions}
\end{table}

Based on experimental observations, radon is assumed to enter the room primarily through the floor at a measurable concentration, while the air supplied through the supply fans is assumed to be radon-free.
 
This gives rise to the following Dirichlet boundary conditions,
\begin{equation*}\label{BC-u}
u = u_f \quad  \text{on }  \Gamma_f \quad \text {and}
\quad      u = 0 \quad  \text{on }   \Gamma_s,
\end{equation*}  
where $u_f$ represents the radon concentration on the floor. 

At the vents and outlets, we assume that radon transport across the boundary is dominated by advection and impose zero diffusive flux. Additionally, the walls and ceiling are considered impervious to radon. This leads to the homogeneous Neumann conditions
\begin{equation*}\label{BC-u-bis}
\frac{\partial u}{\partial{\bf n}}=0\quad\text{ on }\quad\Gamma_e,\,\, \Gamma_w\,\,\text{ and }\,\,\Gamma_v,
\end{equation*} 
where ${\bf n}$ is the outward unit normal to the domain boundary.

For the fluid velocity, we prescribe the velocity on the supply and exhaust fans, while imposing a no-slip condition on the floor and walls,
\begin{equation*}\label{BC-v}
\vv = 0 \quad \text{ on }  \Gamma_f\cup\Gamma_w,\quad 
\vv = \vv_s \quad  \text{ on }  \Gamma_s,\quad 
\vv = \vv_e  \quad\text{on }   \Gamma_e.
\end{equation*} 
At passive air vents, we impose the do-nothing boundary condition \cite{Gr1991},
\begin{equation*}\label{BC-v-bis}
\frac{1}{\Rey} \frac{\partial \vv}{\partial {\bf n}} - p{\bf n}=0\quad\text{ on }\Gamma_v.
\end{equation*}

Therefore, the flow and transport problem given by Eqs. \eqref{eq:mom} to \eqref{bc:neu} with $\bg=0$ and $g=0$ provides a uniform mathematical model for each ventilation strategy described in Table \ref{tab_cases}, according to the definitions of $\Gamma_o$, $\Gamma_N$, $\vv_d$, and $u_d$ given in Table \ref{tab_data}.

\begin{table}[h!]
\centering
\renewcommand{\arraystretch}{1.5}
\setlength{\tabcolsep}{7pt} 
\begin{tabular}{l|cccc}
\hline
 & Cases 1 \& 4 & Case 2 & Case 3 & Case 5 \\
\hline
\makecell[l]{$\Gamma_o$} & $\emptyset$ 
                                   & $\Gamma_v$ 
                                   & $\Gamma_v$ 
                                   & $\Gamma_v$ \\
\hline
\makecell[l]{$\Gamma_N$} & $\Gamma_e\cup\Gamma_w$ 
                                   & $\Gamma_v\cup\Gamma_w$ 
                                   & $\Gamma_e\cup\Gamma_v\cup\Gamma_w$ 
                                   & $\Gamma_e\cup\Gamma_v\cup\Gamma_w$ \\
\hline
\makecell[l]{$u_d$} & $\begin{array}{@{}c@{\;}c@{\;}l@{}}u_f&\text{on}&\Gamma_f\\0&\text{on}&\Gamma_s\end{array}$ 
                                   & $\begin{array}{@{}c@{\;}c@{\;}l@{}}u_f&\text{on}&\Gamma_f\\0&\text{on}&\Gamma_s\end{array}$ 
                                   & $u_f$ on $\Gamma_f$ 
                                   & $\begin{array}{@{}c@{\;}c@{\;}l@{}}u_f&\text{on}&\Gamma_f\\0&\text{on}&\Gamma_s\end{array}$ \\
\hline
\makecell[l]{$\vv_d$} & $\begin{array}{@{}c@{\;}c@{\;}l@{}}\vv_e&\text{on}&\Gamma_e\\\vv_s&\text{on}&\Gamma_s\\0&\text{on}&\Gamma_f\cup\Gamma_w\end{array}$ 
                                   & $\begin{array}{@{}c@{\;}c@{\;}l@{}}\vv_s&\text{on}&\Gamma_s\\0&\text{on}&\Gamma_f\cup\Gamma_w\end{array}$ 
                                   & $\begin{array}{@{}c@{\;}c@{\;}l@{}}\vv_e&\text{on}&\Gamma_e\\0&\text{on}&\Gamma_f\cup\Gamma_w\end{array}$ 
                                   & $\begin{array}{@{}c@{\;}c@{\;}l@{}}\vv_e&\text{on}&\Gamma_e\\\vv_s&\text{on}&\Gamma_s\\0&\text{on}&\Gamma_f\cup\Gamma_w\end{array}$ \\
\hline
\end{tabular}
\caption{Definitions of $\Gamma_o$, $\Gamma_N$, $\vv_d$, and $u_d$ for each ventilation strategy; see Table \ref{tab_cases}}
\label{tab_data}
\end{table}
We next perform a series of numerical experiments to assess and compare the ventilation strategies described above.

\subsection{Numerical tests}
We present several numerical tests to evaluate the performance of the ventilation strategies listed in Table \ref{tab_cases}, using a two-dimensional modeling framework. We assume that the ventilation devices are symmetric with respect to a vertical plane and define the computational domain $\Omega$ as the vertical cross-section of a three-dimensional room along this plane of symmetry; see Fig. \ref{fig:room_sections}. This reduced-dimensional setting provides a suitable framework for illustrating the application of the proposed model and exploring the airflow and radon concentration patterns generated by the different ventilation mechanisms, while keeping the computational cost moderate. A fully quantitative comparison of the ventilation strategies would require three-dimensional simulations, which are beyond the scope of the present work.

The numerical implementation is based on the $\mathrm{NGSolve}$ Python package \cite{NGSolve}. We apply Algorithm \ref{algorithm} with $\varepsilon=1\times10^{-8}$ and meshes of size $h=0.04$, where $h$ denotes the maximum diameter of the triangles in $\mathcal{T}_h$. The room is represented as a rectangle of height $2.4\,\mathrm{m}$ and width $3\,\mathrm{m}$. Its temperature is assumed to be uniform and constant at $20^\circ\mathrm{C}$, and the physical properties of air and radon are set accordingly. The dimensionless velocities at the supply and exhaust fans are defined as $\vv_s=\vv_s^*/V_*$ and $\vv_e=\vv_e^*/V_*$, respectively, where $\vv_s^*$ and $\vv_e^*$ denote the corresponding dimensional velocities. They are assumed to be constant and normal to the corresponding boundary portions. Their magnitudes are both set to $0.001875\,\mathrm{m/s}$,
which is also taken as the reference velocity $V_*$. The reference length is the ceiling height of the experimental room, $L_*=2.4\,\mathrm{m}$, and the kinematic viscosity of air at $20^\circ\mathrm{C}$ is set to $\nu=1.5\times10^{-5}\,\mathrm{m^2/s}$. The radon diffusivity and decay constant are taken as $\delta=1\times10^{-5}\,\mathrm{m^2/s}$ and $\lambda=0.1812\,\mathrm{day}^{-1}$, respectively \cite{Romero2021}. 

The characteristic size of the air vents and supply/exhaust fans is set to $r=0.2\,\mathrm{m}$, while $r=0.235\,\mathrm{m}$ is used for the air exchanger, consistently with the diameter
of a commercially available reference device. 
Finally, the radon concentration at the floor is prescribed in dimensionless form as $u_f=u_f^*/u_*$, where $u_f^*$ denotes the corresponding dimensional concentration and
$u_*$ is the reference concentration. Here we take $u_*=u_f^*=1100\,\mathrm{Bq/m^3}$. Table \ref{tab_parameters} summarizes the parameter values.

\begin{table}[h!]
\centering
\renewcommand{\arraystretch}{1.5} 
\begin{tabular}{l|ccccc}
\hline
Parameter & $L_*$ & $V_*$ & $\nu$ & $\delta$ & $\lambda$ \\
\hline
Value & $2.4\,\textrm{m}$ & $0.001875\,\mathrm{m/s}$ & $1.5\times10^{-5}\,\textrm{m}^2/\textrm{s}$ & $1\times 10^{-5}\,\textrm{m}^2/\textrm{s}$ & $0.1812\,\textrm{day}^{-1}$ \\
\hline
\end{tabular}
\caption{Parameter setting for the simulations.}
\label{tab_parameters}
\end{table}

The current parameter setting corresponds to
$\Rey=300$, $\Pec=450$, and $\Dam=0.0027$; 
see Table \ref{tab_ad_parameters}. The relatively large P\'eclet number indicates that advective transport is dominant over molecular diffusion, while the small Damk\"{o}hler number indicates that radioactive decay occurs on a much longer time scale than transport. Thus, under the present parameter setting, radon redistribution is primarily governed by the ventilation-induced airflow. 
\begin{table}[h!]
\centering
\renewcommand{\arraystretch}{1.5} 
\begin{tabular}{l|ccc}
\hline
Parameter & $\Rey$ & $\Pec$ & $\Dam$ \\
\hline
Value & $300$ & $450$ & $0.0027$ \\
\hline
\end{tabular}
\caption{Non-dimensional Reynolds, Péclet, and Damköhler numbers.}
\label{tab_ad_parameters}
\end{table}

As is standard in the numerical approximation of Navier--Stokes problems, the small-data assumptions derived in Sections~\ref{sec:prob} and~\ref{sec:num} are only sufficient conditions for the theoretical analysis; we test the method using physically relevant parameters and boundary data beyond this theoretical regime.

\begin{figure}[H]
    \centering
    \includegraphics[width=0.5
    \linewidth]{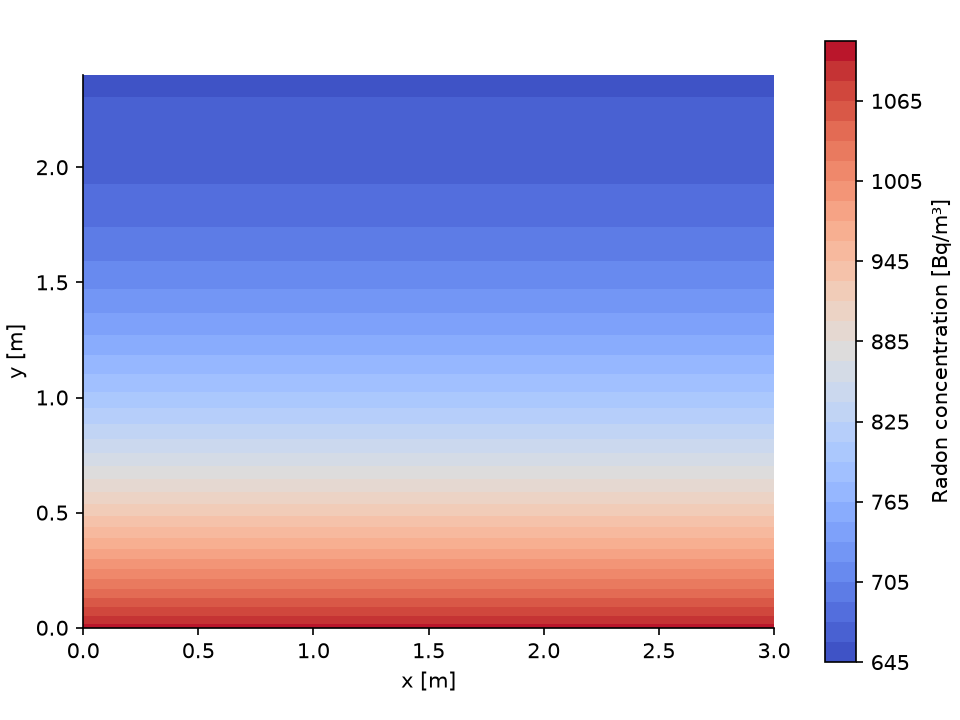}
    \caption{Radon concentration in the absence of ventilation ($\vv_s=\vv_e=0$)}
    \label{fig:Case0}
\end{figure}

\begin{figure}[H]
\centering
\begin{subfigure}[b]{0.49\linewidth}
\includegraphics[width=\linewidth]{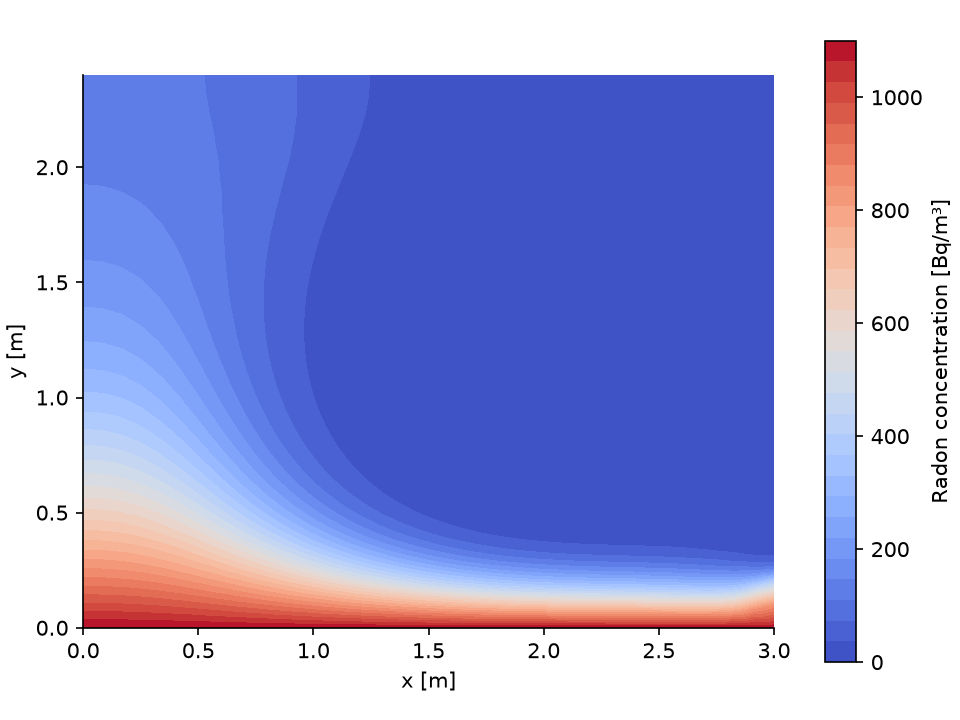}
\caption{Radon concentration ($\mathrm{Bq/m^{3}}$)}
\label{fig:gas_concentration_1}
\end{subfigure}
\begin{subfigure}[b]{0.49\linewidth}
\includegraphics[width=\linewidth]{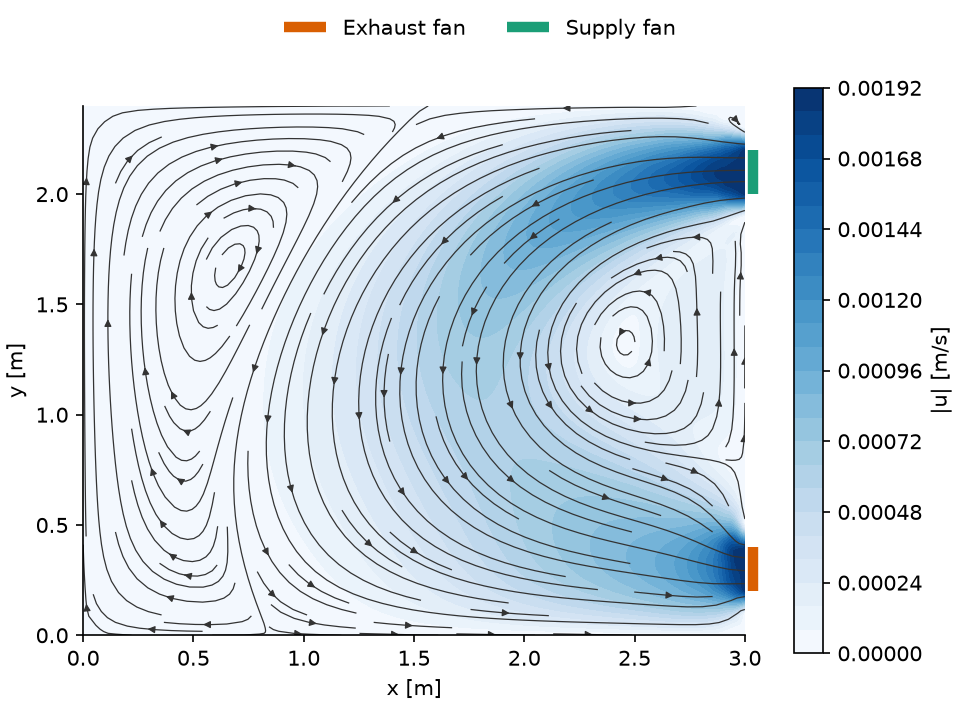}
\caption{Velocity field ($\mathrm{m}/\mathrm{s}$)}
\label{fig:Case1-velocity}
\end{subfigure}
\caption{Case 1: Supply fan (top) and exhaust fan (bottom)}
\label{fig:Case1}
\end{figure}

\begin{figure}[H]
\centering
\begin{subfigure}[b]{0.49\linewidth}
\includegraphics[width=\linewidth]{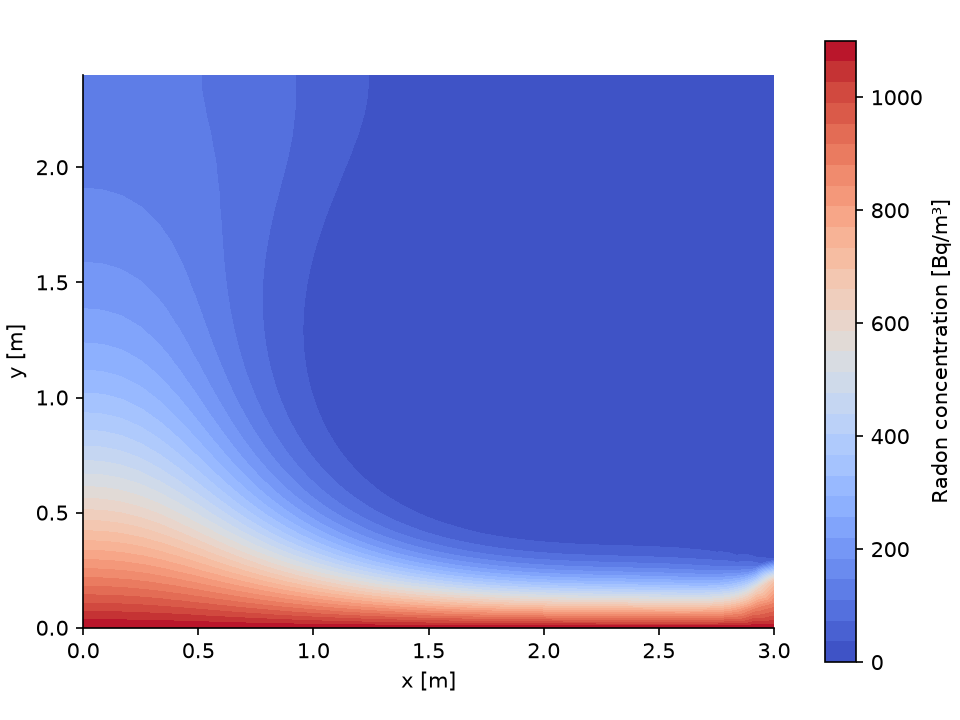}
\caption{Radon concentration ($\mathrm{Bq/m^{3}}$)}
\end{subfigure}
\begin{subfigure}[b]{0.49\linewidth}
\includegraphics[width=\linewidth]{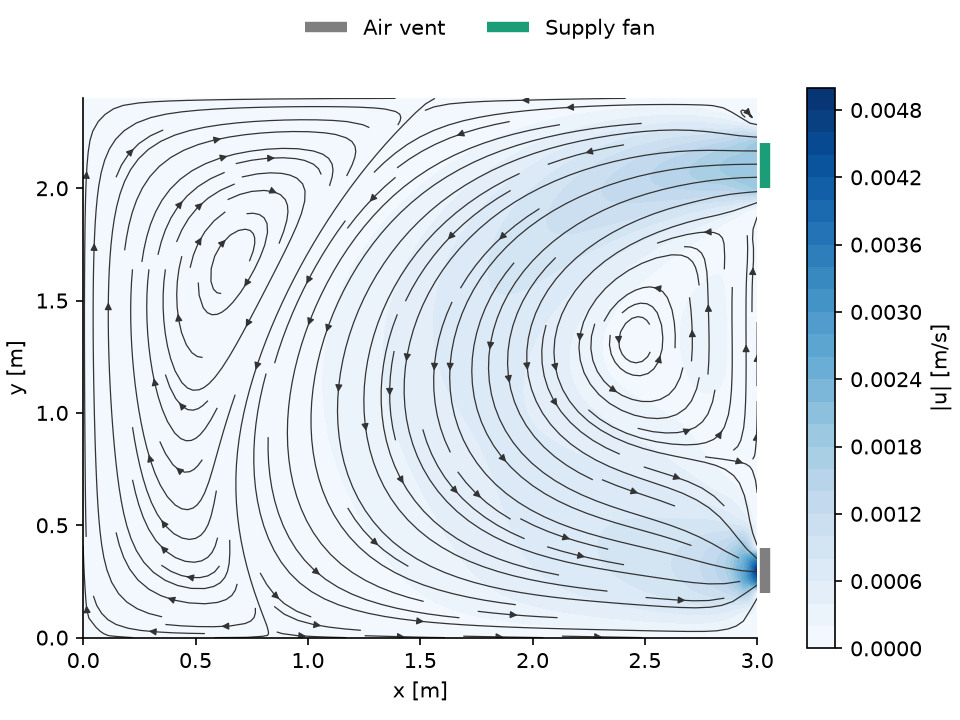}
\caption{Velocity field ($\mathrm{m}/\mathrm{s}$)}
\label{fig:Case2-velocity}
\end{subfigure}
\caption{Case 2: Supply fan (top) and air vent (bottom)}
\label{fig:Case2}
\end{figure}

\begin{figure}[H]
\centering
\begin{subfigure}[b]{0.49\linewidth}
\includegraphics[width=\linewidth]{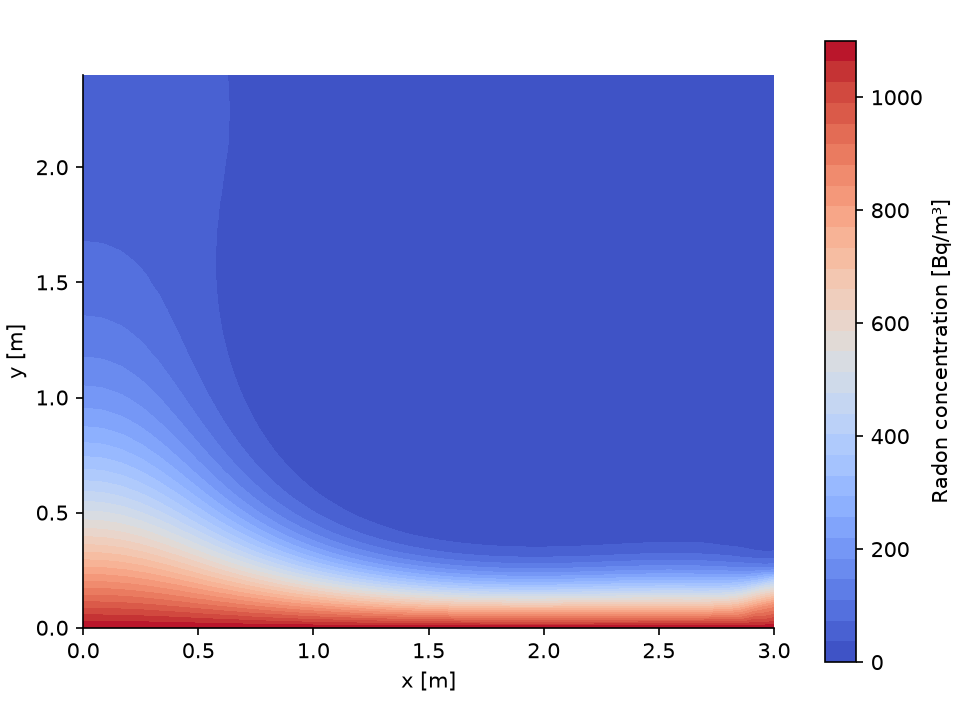}
\caption{Radon concentration ($\mathrm{Bq/m^{3}}$)}
\end{subfigure}
\begin{subfigure}[b]{0.49\linewidth}
\includegraphics[width=\linewidth]{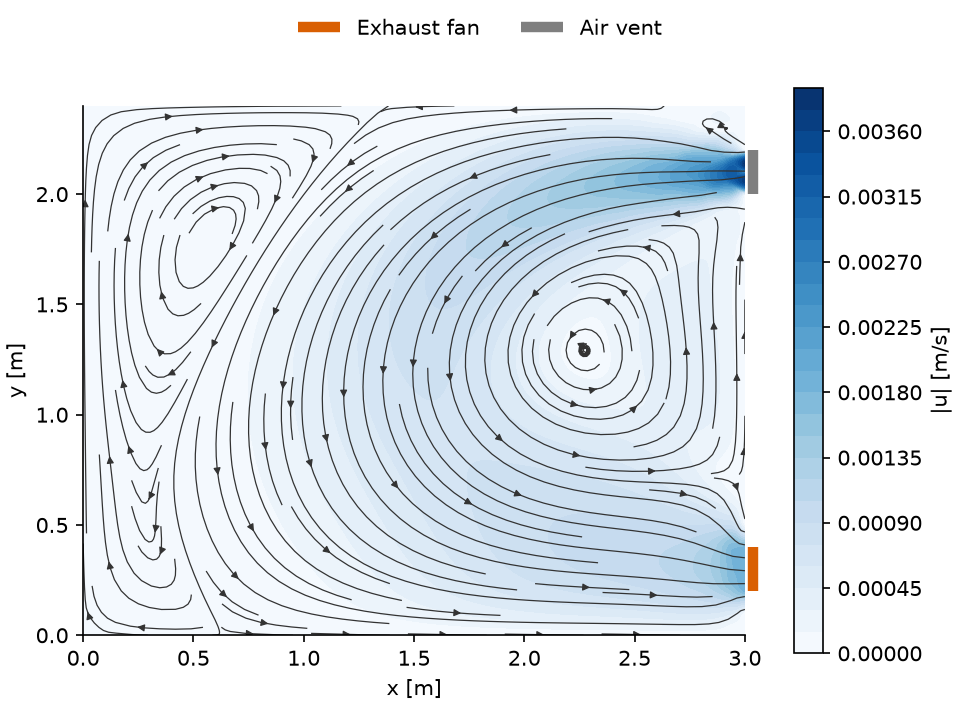}
\caption{Velocity field ($\mathrm{m}/\mathrm{s}$)}
\label{fig:Case3-velocity}
\end{subfigure}
\caption{Case 3: Air vent (top) and exhaust fan (bottom)}
\label{fig:Case3}
\end{figure}

\begin{figure}[H]
\centering
\begin{subfigure}[b]{0.49\linewidth}
\includegraphics[width=\linewidth]{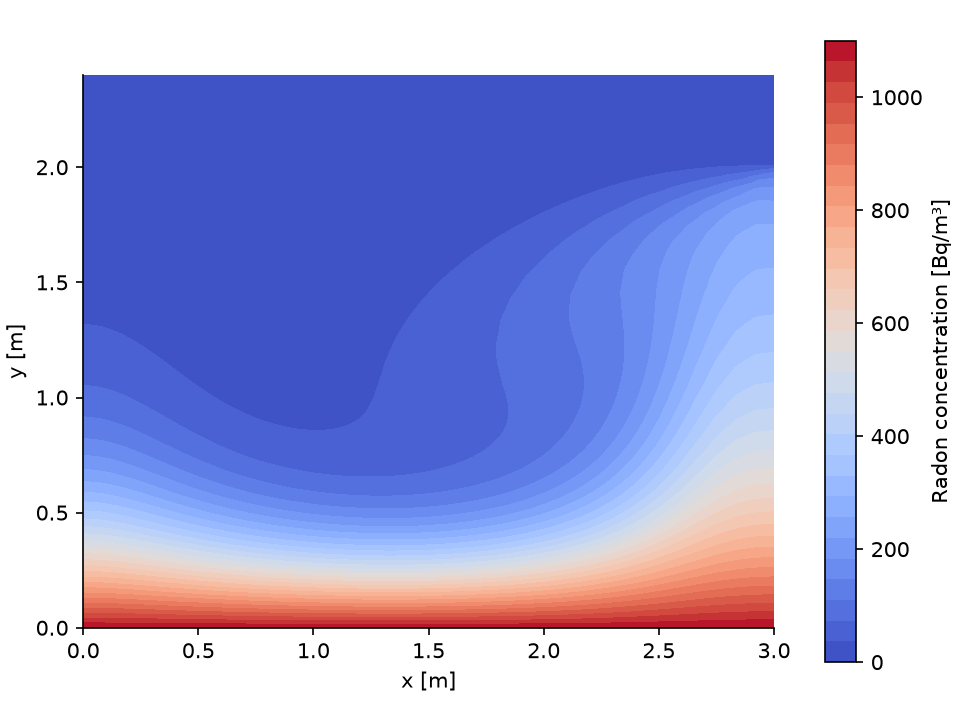}
\caption{Radon concentration ($\mathrm{Bq/m^{3}}$)}
\end{subfigure}
\begin{subfigure}[b]{0.49\linewidth}
\includegraphics[width=\linewidth]{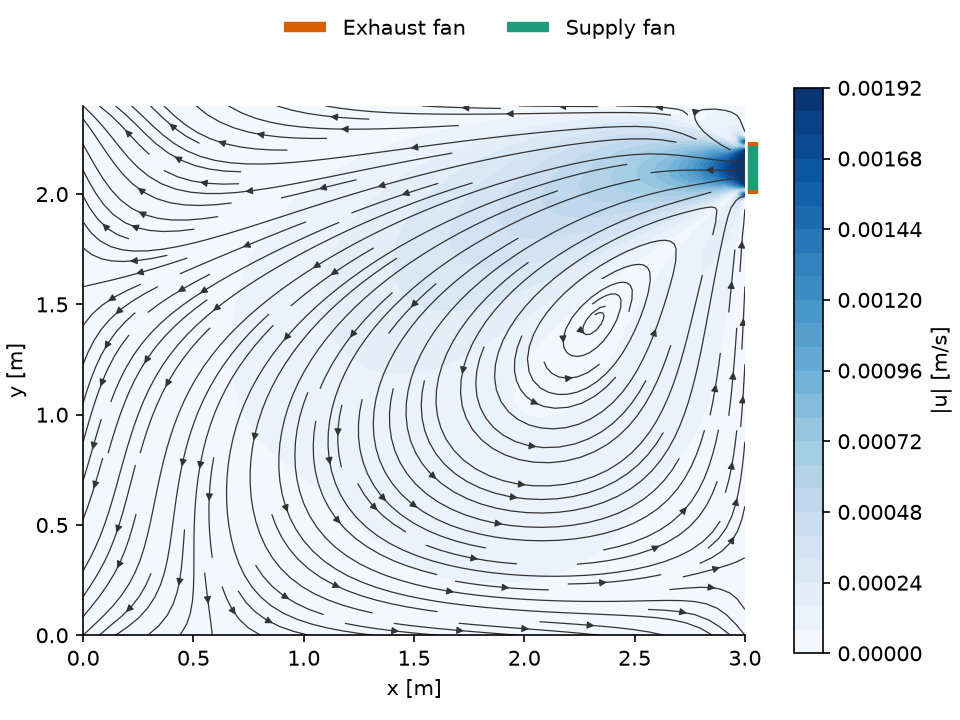}
\caption{Velocity field ($\mathrm{m}/\mathrm{s}$)}
\label{fig:Case4-velocity}
\end{subfigure}
\caption{Case 4: Air exchanger (top)}
\label{fig:Case4}
\end{figure}

\begin{figure}[H]
\centering
\begin{subfigure}[b]{0.49\linewidth}
\includegraphics[width=\linewidth]{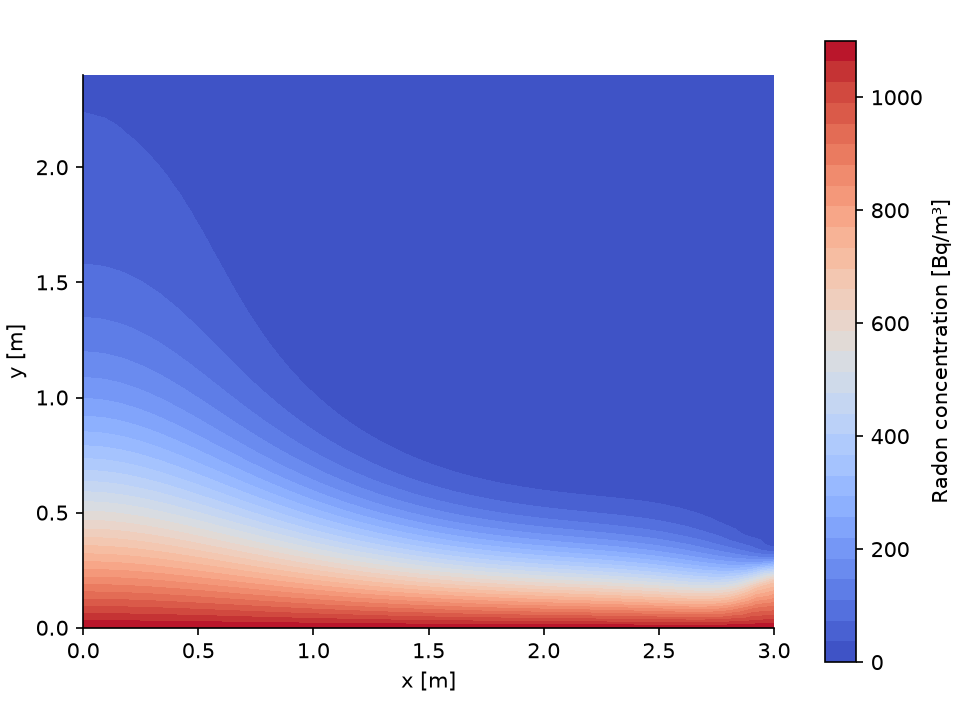}
\caption{Radon concentration ($\mathrm{Bq/m^{3}}$)}
\end{subfigure}
\begin{subfigure}[b]{0.49\linewidth}
\includegraphics[width=\linewidth]{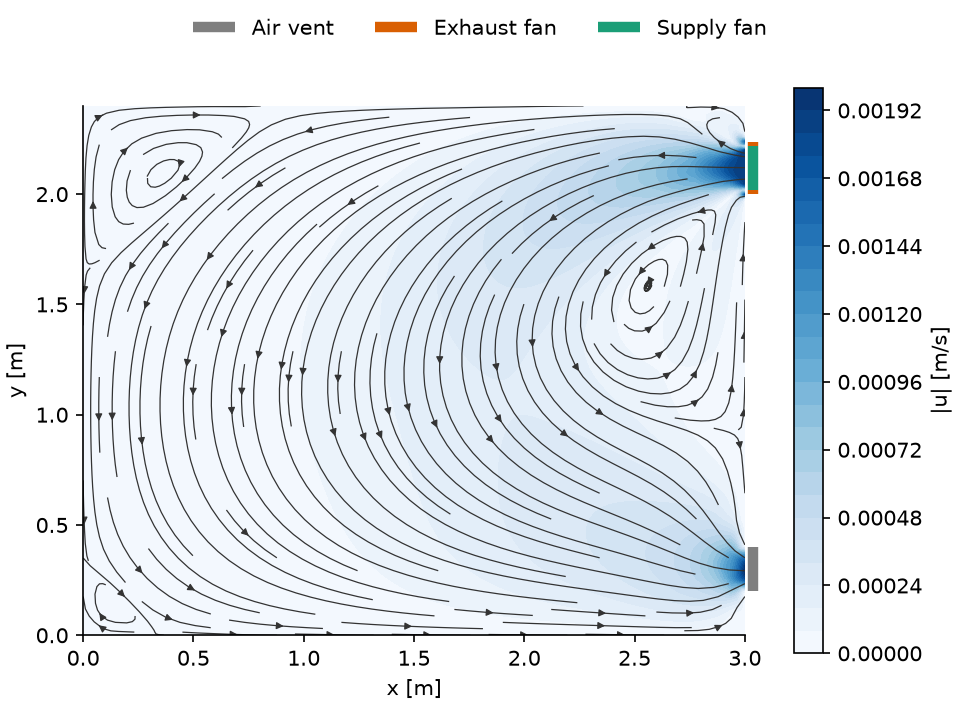}
\caption{Velocity field ($\mathrm{m}/\mathrm{s}$)}
\label{fig:Case5-velocity}
\end{subfigure}
\caption{Case 5: Air exchanger (top) and air vent (bottom)}
\label{fig:Case5}
\end{figure}

Figure \ref{fig:Case0} shows the radon concentration in the absence of ventilation, that is, taking $\vv_s=\vv_e=0$, $\Gamma_D^u=\Gamma_f$, and $\Gamma_o=\emptyset$. Figs. \ref{fig:Case1} to \ref{fig:Case5} present the radon concentration and the velocity field for Cases 1 to 5 in Table \ref{tab_cases}, respectively. In all cases, the results are reported in dimensional form, with velocities scaled as $V_*\vv$ and radon concentrations as $u_*\,u$. Additionally, for each case, we compute the average radon concentration as
\begin{equation*}
u_{avg} = \frac{1}{|\Omega|}\int_\Omega u_*\,u_h,
\end{equation*}
where $u_h$ is the numerical approximation of the radon concentration, obtained using the method described in Sect. \ref{sec:num}.

The results are summarized in Table \ref{tab_results}, together with the percentage reduction relative  to the no-ventilation condition.

\begin{table}[h!]
\centering
\begin{tabular}{lcc}
\hline\noalign{\smallskip}
Ventilation strategy & $u_{avg}$& $r_p$\\
\noalign{\smallskip}\hline\noalign{\smallskip}
Case 0: Absence of ventilation ($\vv_s=\vv_e=0$)    & 800.5  & - \\
Case 1: Supply fan (top) and exhaust fan (bottom)     & 154.5 & 80.70 \%\\
Case 2: Supply fan (top) and air vent (bottom)      & 154.4 & 80.71 \%\\
Case 3: Air vent (top) and exhaust fan (bottom)         & 117.8 & 85.28 \%\\
Case 4: Air exchanger (top)  & 208.7 & 73.93 \%\\
Case 5: Air exchanger (top) and air vent (bottom)   & 158.8 & 80.16 \%\\
\noalign{\smallskip}\hline
\end{tabular}
\caption{Average radon concentration $u_{avg}$ and percentage of reduction $r_p$}
\label{tab_results} 
\end{table}

 The results in Table \ref{tab_results} show that all ventilation strategies lead to a substantial reduction in indoor radon concentration, even at the relatively low supply and exhaust fan velocities considered. The reduction rates range from $73.93\%$ (Case 4) to $85.28\%$ (Case 3). Within the present two-dimensional setting, the results also indicate that bottom ventilation plays an important role in reducing radon levels. Indeed, the smallest reduction is obtained when bottom ventilation is absent (Case 4), and adding a passive air vent at the bottom to the same configuration (Case 5) raises the reduction to $80.16\%$. Cases 1 and 2, with a supply fan at the top and either an exhaust fan or an air vent at the bottom, yield practically the same reduction ($80.70\%$ and $80.71\%$, respectively), so the difference between Case 4 and the remaining configurations with upper supply is approximately $6$--$7$ percentage points. The largest reduction is obtained in Case 3, which combines an exhaust fan at the bottom with a passive air vent at the top, exceeding Cases 1, 2 and 5 by approximately $5$ percentage points. In addition, Case 5 exhibits a more distributed recirculation pattern (see Fig. \ref{fig:Case5-velocity}), without the isolated recirculation zones observed in Cases 1 and 2 (see Figs. \ref{fig:Case1-velocity} and \ref{fig:Case2-velocity}). It is worth noting that the passive air vents in Cases 2 and 3 exhibit net outflow and inflow, respectively, whereas in Case 5 the net airflow through the passive vent is zero due to the balance between supply and exhaust.
This illustrates a distinctive feature of the do-nothing boundary condition: the direction and magnitude of the airflow through a passive opening are determined by the interaction with the other ventilation mechanisms rather than prescribed a priori.

\setlength{\textfloatsep}{8pt}
\setlength{\floatsep}{8pt}
\setlength{\intextsep}{8pt}

\begin{figure}[H]
    \centering
    \includegraphics[width=0.7\linewidth]{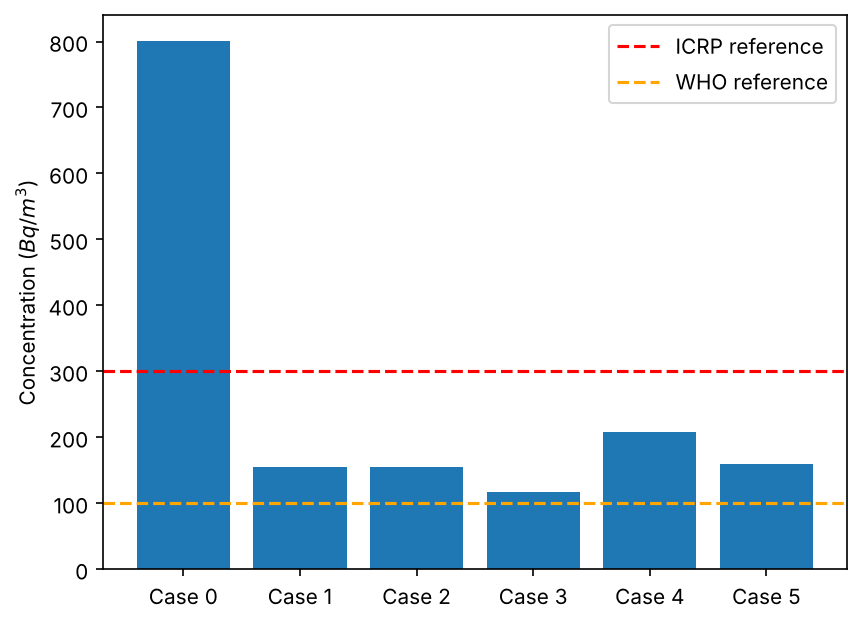}
    \caption{Summary of radon concentrations. Case 0: Absence of ventilation. Case 1: Supply fan (top) and exhaust fan (bottom). Case 2: Supply fan (top) and air vent (bottom). Case 3: Air vent (top) and exhaust fan (bottom). Case 4: Air exchanger (top). Case 5: Air exchanger (top) and air vent (bottom).}
    \label{fig:summary}
\end{figure}

Finally, Fig. \ref{fig:summary} summarizes the average radon concentrations obtained for the different ventilation strategies and compares them with the ICRP and WHO reference levels.

\section{Conclusions}\label{sec:concl} In this work, we developed a unified mathematical framework for modeling indoor radon transport under different ventilation strategies. The model couples the stationary incompressible Navier–Stokes equations with an advection-diffusion-reaction equation for radon transport and incorporates both forced and passive ventilation mechanisms through suitable boundary conditions. Particular attention was given to passive openings, which were modeled through the classical do-nothing boundary condition. Unlike approaches in which the flow direction, velocity, or air-exchange rate at an opening is prescribed a priori, this condition allows both the direction and magnitude of the airflow through a passive opening to be determined as part of the solution.

We established well-posedness of the coupled problem under suitable assumptions, together with a maximum principle and continuous dependence estimates for the scalar variable. These qualitative properties strengthen the robustness of the model by ensuring that physically meaningful features of the radon concentration are preserved and that the solution responds continuously to variations in the model data. The analysis includes both the classical full Dirichlet setting and mixed velocity boundary conditions associated with passive openings. For the latter case, we provided an alternative proof of the inf-sup condition for the velocity-pressure formulation, based on the classical result for zero-mean functions and the construction of a velocity field with nonzero flux through the outflow boundary. We further proved the corresponding uniform discrete inf-sup condition for Taylor--Hood elements, extending the classical stability result to pressure spaces without the zero-mean restriction. We also established the existence, uniqueness, and convergence of the finite element approximation and derived error estimates under appropriate assumptions on the data.

The numerical experiments illustrate the applicability of the proposed model to indoor radon mitigation. Within the two-dimensional setting considered here, all the ventilation configurations produced substantial reductions in the average radon concentration, ranging from $73.93\%$ to $85.28\%$.
The largest reductions among the cases considered were obtained for configurations combining upper and lower ventilation mechanisms. 
Moreover, the simulations showed that passive openings may act as inlets, outlets, or both simultaneously, depending on the overall ventilation configuration,
illustrating in practice the flexibility provided by the do-nothing boundary condition. All the strategies reduced the average radon concentration below the ICRP reference level of $300\,\mathrm{Bq/m^3}$, although none reached the WHO reference level of $100\,\mathrm{Bq/m^3}$ under the operating conditions considered. In particular, the results obtained for configurations involving passive openings suggest their potential as low-cost solutions for indoor radon mitigation.

The numerical study presented here is intended as an application of the proposed framework rather than as a fully quantitative assessment of ventilation strategies in three-dimensional rooms. Nevertheless, the substantial reductions obtained even for the relatively low supply and exhaust velocities considered suggest the potential of ventilation-based interventions for mitigating indoor radon accumulation. A fully quantitative comparison would require three-dimensional simulations and a broader exploration of operating conditions and geometries.

Finally, this work forms part of a broader research effort aimed at understanding and mitigating indoor radon exposure in Argentina, where systematic information on indoor radon remains limited. Natural extensions of the present study include time-dependent models and three-dimensional numerical simulations. The mathematical and computational framework developed here also provides a basis for the formulation of PDE-constrained optimization problems, including the optimization of ventilation schedules and the location of ventilation devices to maintain indoor radon concentrations below prescribed reference levels.

\section*{Acknowledgements}
Mar\'ia Gabriela Armentano and Mauricio Mendiluce were partially supported by Consejo Nacional de Investigaciones Cient\'ificas y T\'ecnicas (CONICET) grant PIP11220220100246CO and by Universidad de Buenos Aires grant 20020170100056BA. Andrea Ceretani
and Sebasti\'an Oriolo
acknowledge the support from Facultad de Ciencias Exactas y Naturales, Universidad de Buenos Aires, through the +4I Project ``Rad\'on y su impacto socio-ambiental'', and from Universidad de Buenos Aires through grant 20020250300058BA. The authors are particularly grateful to 
Ivana Oz\'an (IGEBA-UBA-CONICET, Argentina) 
for sharing valuable information and data, and for her interest in and support of this research. Empirical data provided and collected at the residence of Eng. Juan Manuel V\'azquez (C\'ordoba, Argentina) were essential for building the model, and the authors gratefully acknowledge his collaboration.

\bibliographystyle{abbrv}
\bibliography{references}

@Article{CeHuRa2023,
  Title                    = {Optimal conduit shape for {S}tokes flow},
  Author                   = {Ceretani, A.N. and Hu, W. and Rautenberg, C.N.},
  Journal                  = {System $\&$ Control Letters},
  Year                     = {2023},
  Pages                    = {105461},
  Volume                   = {173},
}

@article{KrNe2018,
	Author = {Kra\v{c}mar, S. and Neustupa, J.},
	Doi = {10.1002/mana.201700228},
	Journal = {Mathematische Nachrichten},
	Pages = {1801--1814},
	Publisher = {Wiley},
	Title = {Modeling of the unsteady flow through a channel with an artificial outflow condition by the {N}avier-{S}tokes variational inequality},
	Year = {2018},
    number = {11-12},
    volume = {291}}

@article{FeNe2013,
	Author = {M. Feistauer and T. Neustupa},
	Doi = {10.1007/s00021-013-0135-4},
	Journal = {Journal of Mathematical Fluid Mechanics},
	Number = {4},
	Pages = {701--715},
	Publisher = {Springer Nature},
	Title = {On the Existence of a Weak Solution of Viscous Incompressible Flow Past a Cascade of Profiles with an Arbitrarily Large Inflow},
	Volume = {15},
	Year = {2013}}

@article{BrMu2014,
	Author = {Braack, M. and Mucha, P.},
	Journal = {Journal of Computational Mathematics},
	Number = {5},
	Pages = {507--521},
	Title = {Directional do-nothing condition for the {N}avier-{Stokes} equations},
	Volume = {32},
	Year = {2014}}

@article{BeKu2012-a,
	Author = {M. Bene{\v{s}} and P. Ku{\v{c}}era},
	Doi = {10.1007/s00013-012-0387-x},
	Journal = {Archiv der Mathematik},
	Number = {5},
	Pages = {487--497},
	Publisher = {Springer Nature},
	Title = {Solutions of the {N}avier{\textendash}{S}tokes equations with various types of boundary Conditions},
	Volume = {98},
	Year = {2012}}

@book{Gr1985,
	author = {Grisvard, Pierre},
	publisher = {Pitman (Advanced Publishing Program), Boston, MA},
	series = {Monographs and Studies in Mathematics},
	title = {Elliptic problems in nonsmooth domains},
	volume = {24},
	year = {1985}}

@article{BeKu2016,
	Author = {Bene\v{s}, M. and Ku\v{c}era, P.},
	Doi = {10.1002/mana.201400046},
	Journal = {Mathematische Nachrichten},
	Number = {2-3},
	Pages = {194--212},
	Publisher = {Wiley-Blackwell},
	Title = {Solutions to the {N}avier-{S}tokes equations with mixed boundary conditions in two-dimensional bounded domains},
	Volume = {289},
	Year = {2016}}

@article{BeEtAl2018,
	Author = {Bertoglio, C. and Caiazzo, A. and Bazilevs, Y. and Braack, M. and Esmaily, M. and Gravemeier, V. and Marsden, A. and Pironneau, O. and Vignon-Clementel, I. and Wall, W.},
	Doi = {10.1002/cnm.2918},
	Journal = {International Journal for Numerical Methods in Biomedical Engineering},
	Number = {2},
	Pages = {e2918},
	Publisher = {Wiley-Blackwell},
	Title = {Benchmark problems for numerical treatment of backflow at open boundaries},
	Volume = {34},
	Year = {2018}}

@article{Andersen2001,
  author = {Andersen, C. E.},
  title = {Numerical modelling of radon-222 entry into houses: an outline of techniques and results},
  journal = {Science of the Total Environment},
  volume = {272},
  number = {1-3},
  pages = {33--42},
  year = {2001}
}

@article{Baltrocchi2023,
  author = {Baltrocchi, A. P. D. and Maggi, L. and Dal Lago, B. and Torretta, V. and Szabó, M. and Nasirov, M. and Kabilov, E. and Rada, E. C.},
  title = {Mechanisms of diffusion of radon in buildings and mitigation techniques},
  journal = {Sustainability},
  volume = {16},
  number = {1},
  pages = {324},
  year = {2024}
}

@article{Chen2025,
  author = {Chen, Q. and Jiang, C. and Huang, M. Z. and Liu, Y. and Zhang, Q. and Jiang, Y. and Feng, S.},
  title = {An {O}pen{FOAM} solver for radon migration in indoor spaces},
  journal = {Radiation Physics and Chemistry},
  volume = {239},
pages = {113311},
year = {2026}
}

@article{Ciarlet2013,
  author  = {Ciarlet, Jr., Patrick},
  title   = {Analysis of the {S}cott--{Z}hang interpolation in the fractional order {S}obolev spaces},
  journal = {Journal of Numerical Mathematics},
  year    = {2013},
  volume  = {21},
  number  = {3},
  pages   = {173--180},
  doi     = {10.1515/jnum-2013-0007}
}

@article{Darby2005,
  author = {Darby, S. and Hill, D. and Auvinen, A. and Barros-Dios, J. and Baysson, H. and Bochicchio, F. and others},
  title = {Radon in homes and risk of lung cancer: collaborative analysis of individual data from 13 European case-control studies},
  journal = {BMJ},
  volume = {330},
  number = {7485},
  pages = {223},
  year = {2005},
  doi = {10.1136/bmj.38308.477650.63}
}

@misc{EPA2011,
  author = {{EPA}},
  title = {Protecting People and Families from Radon. {A} Federal Action Plan for Saving Lives},
  year = {2011},
  url = {https://www.epa.gov/sites/production/files/201408/documents/Federal_Radon_Action_Plan.pdf}
}

@misc{EURATOM2013,
  author = {{EURATOM}},
  title = {Council Directive 2013/59/Euratom laying down basic safety standards for protection against the dangers arising from exposure to ionising radiation},
  year = {2013},
  url = {http://data.europa.eu/eli/dir/2013/59/2014-01-17}
}

@article{Groves2006,
  author = {Groves-Kirkby, C. J. and Denman, A. R. and Phillips, P. S. and Crockett, R. G. and Woolridge, A. C. and Tornberg, R.},
  title = {Radon mitigation in domestic properties and its health implications—a comparison between during-construction and post-construction radon reduction},
  journal = {Environment International},
  volume = {32},
  number = {4},
  pages = {435--443},
  year = {2006}
}

@article{McGrath2021,
  author = {McGrath, J. A. and Aghamolaei, R. and O'Donnell, J. and Byrne, M. A.},
  title = {Factors influencing radon concentration during energy retrofitting in domestic buildings: A computational evaluation},
  journal = {Building and Environment},
  volume = {194},
  pages = {107712},
  year = {2021}
}

@article{Reddy1991,
  author = {Reddy, T. A. and Gadsby, K. J. and Black, H. E. III and Harrje, D. T. and Sextro, R. G.},
  title = {Modeling air flow dynamics in radon mitigation systems: a simplified approach},
  journal = {Journal of the Air \& Waste Management Association},
  volume = {41},
  number = {11},
  pages = {1476--1482},
  year = {1991}
}

@article{Wang2022-,
  author = {Wang, B. and Song, T. and Li, J. and Zhang, X. and Li, Y. and Han, X. and Yang, X.},
  title = {Design on intermittent ventilation strategy for radon removal in underground space},
  journal = {Journal of Environmental Radioactivity},
  volume = {253},
  pages = {107007},
  year = {2022}
}

@article{Wang2022,
  author = {Wang, C. and Liu, J. and Yu, C. W. and Xie, D.},
  title = {Numerical analysis for the optimization of multi-parameters stratum ventilation and the effect on radon dispersion},
  journal = {Journal of Building Engineering},
  volume = {62},
  pages = {105375},
  year = {2022}
}

@article{Harrison2020,
  author  = {Harrison, J. and Marsh, J.},
  title   = {{ICRP} recommendations on radon},
  journal = {Annals of the ICRP},
  volume  = {49},
  number  = {1 Suppl},
  pages   = {68--76},
  year    = {2020},
  doi     = {10.1177/0146645320931974}
}

@misc{ICRP2010,
  author = {{ICRP}},
  title = {{ICRP} Publication 115: Lung Cancer Risk from Radon and Progeny and Statement on Radon},
  journal = {Annals of the ICRP},
  volume = {40},
  pages = {11--22},
  year = {2010},
  url = {https://www.icrp.org/publication.asp?id=icrp%20publication%20115}
}

@book{WHO2009,
  author = {{WHO}},
  title = {WHO handbook on indoor radon: a public health perspective},
  publisher = {World Health Organization},
  year = {2009}
}

@article{Ozan2025,
  author  = {Ozán, I. and Oriolo, S. and Maffini, N. and Esteban, F. and Ferreyro, I. and Temprano, D. and Cantera, C. and Sívori, M. and Zárate, H. and Rodrigues Ferreira Maltez, D. and Ceretani, A. and Torriglia, S. and Ostera, H.},
  title   = {Indoor radon in the {P}unilla {V}alley ({C}órdoba, {A}rgentina): sources, controls and perspectives},
  journal = {Environmental Earth Sciences},
  year    = {2026},
  volume = {85},
  pages = {30}
}

@book{Ga2011,
	Address = {New York},
	Author = {Galdi, G. P.},
	Publisher = {Springer Science $+$ Business Media},
	Title = {An introduction to the mathematical theory of the {N}avier-{S}tokes equations},
	Year = {2011}}

@book{girault1986,
  author    = {Girault, Vivette and Raviart, Pierre-Arnaud},
  title     = {Finite Element Methods for {Navier}-{Stokes} Equations: Theory and Algorithms},
  edition   = {Extended version of the 1979 publication},
  series    = {Springer Series in Computational Mathematics},
  volume    = {5},
  year      = {1986},
  publisher = {Springer, Berlin, Heidelberg}
}

@article{BrRaRi1980,
  author    = {Brezzi, F. and Rappaz, J. and Raviart, P.-A.},
  title     = {Finite dimensional approximation of nonlinear problems. Part I: Branches of nonsingular solutions},
  journal    = {Numerische Mathematik},
  volume    = {36},
  pages      = {1--25},
  year = {1980}
}

@article{Gr1991,
	Author = {Gresho, P. M.},
	Journal = {Computer Methods in Applied Mechanics and Engineering},
	Pages = {201--252},
	Title = {Some current {CFD} issues relevant to the incompressible {N}avier-{S}tokes equations},
	Volume = {87},
	Year = {1991}}

@Article{gunzburger1983,
     Author = {Gunzburger, Max D. and Peterson, Janet S.},
     Title = {On conforming finite element methods for the inhomogeneous stationary {Navier}-{Stokes} equations},
     FJournal = {Numerische Mathematik},
     Journal = {Numer. Math.},
     ISSN = {0029-599X},
     Volume = {42},
     Pages = {173--194},
     Year = {1983},
     Language = {English},
     zbMATH = {3892772},
     Zbl = {0559.76026}
}

@article{Khan2019,
  author = {Khan, S. M. and Gomes, J. and Krewski, D. R.},
  title = {Radon interventions around the globe: A systematic review},
  journal = {Heliyon},
  volume = {5},
  number = {5},
  pages = {e01737},
  year = {2019}
}

@article{Kouroukla2024,
  author = {Kouroukla, E. and Gooding, T. D. and Fonseca, H. S.},
  title = {Analysis of radon mitigation methods: 10-year review},
  journal = {Journal of Radiological Protection},
  volume = {44},
  number = {3},
  pages = {031503},
  year = {2024}
}

@article{Rodriguez2018,
  author = {Rodríguez-Martínez, A. and Torres-Dur\'an, M. and Barros-Dios, J. and Ruano-Ravina, A.},
  title = {Residential radon and small cell lung cancer: A systematic review},
  journal = {Cancer Letters},
  volume = {426},
  pages = {57--62},
  year = {2018},
  doi = {10.1016/j.canlet.2018.04.003}
}

@article{SZ1990,
  author  = {Scott, L. Ridgway and Zhang, Shangyou},
  title   = {Finite element interpolation of nonsmooth functions satisfying boundary conditions},
  journal = {Mathematics of Computation},
  year    = {1990},
  volume  = {54},
  number  = {190},
  pages   = {483--493},
  doi     = {10.1090/S0025-5718-1990-1011446-7}
}

@Book{temam1977,
 Author = {Temam, Roger},
 Title = {Navier-{Stokes} equations. {Theory} and numerical analysis},
 FSeries = {Studies in Mathematics and its Applications},
 Series = {Stud. Math. Appl.},
 ISSN = {0168-2024},
 Volume = {2},
 Year = {1977},
 Publisher = {North-Holland},
 Address = {Amsterdam},
 Language = {English},
 zbMATH = {3595655},
 Zbl = {0383.35057}
}

@article{Turner2011,
  author = {Turner, M. and Krewski, D. and Chen, Y. and Pope, C. and Gapstur, S. and Thun, M.},
  title = {Radon and lung cancer in the {A}merican {C}ancer {S}ociety cohort},
  journal = {Cancer Epidemiology Biomarkers \& Prevention},
  volume = {20},
  number = {3},
  pages = {438--448},
  year = {2011},
  doi = {10.1158/1055-9965.EPI-10-1153}
}

@article{Verfurth1985,
  author  = {Verf{\"u}rth, R{\"u}diger},
  title   = {Finite element approximation of steady {N}avier-{S}tokes equations with mixed boundary conditions},
  journal = {RAIRO Mod{\'e}lisation Math{\'e}matique et Analyse Num{\'e}rique},
  volume  = {19},
  number  = {3},
  pages   = {461--475},
  year    = {1985}
}

@article{Xie2021,
title = {A study on the three-dimensional unsteady state of indoor radon diffusion under different ventilation conditions},
journal = {Sustainable Cities and Society},
volume = {66},
pages = {102599},
year = {2021},
author = {Dong Xie and Yangxi Wu and Chenhua Wang and Chuck Wah Yu and Ling Tian and Hanqing Wang},
}

@book{john2016,
  author    = {John, Volker},
  title     = {Finite Element Methods for Incompressible Flow Problems},
  series    = {Springer Series in Computational Mathematics},
  volume    = {51},
  year      = {2016},
  publisher = {Springer, Cham}
}

@misc{BrRi2025,
  author        = {Braack, Malte and Richter, Thomas},
  title         = {Inf-sup condition for {Stokes} with outflow condition},
  year          = {2025},
  eprint        = {2502.02146},
  archivePrefix = {arXiv},
  primaryClass  = {math.AP},
  note = {arXiv:2502.02146}
}

@article{Romero2021,
  author  = {Romero-Mujalli, G. and Roisenberg, A. and Cordova-Gonzalez, A. and Stefano, P.H.P.},
  title   = {Indoor radon concentration and a diffusion model in dwellings situated in a subalkaline granitoid area, {S}outhern {B}razil},
  journal = {Environmental Earth Sciences},
  volume  = {80},
  pages   = {555},
  year    = {2021},
  doi     = {10.1007/s12665-021-09849-3}
}

@article{NGSolve,
  author  = {Schöberl, Joachim},
  title   = {C++11 {I}mplementation of {F}inite {E}lements in {NGS}olve},
  journal = {ASC Report 30/2014, Institute for Analysis and Scientific Computing, Vienna University of Technology},
  year    = {2014},
  url     = {https://ngsolve.org}
}

\end{document}